\documentclass[11pt,a4paper,reqno]{amsart}
\usepackage[hmargin=31mm,top=29mm,bottom=30mm]{geometry}
\usepackage{lmodern}
\usepackage{amssymb,tikz,flafter}
\definecolor{sea}{HTML}{006B70}
\usepackage[colorlinks,linkcolor=sea,citecolor=sea,urlcolor=sea]{hyperref}
\newcommand{\R}{\mathbb R}
\newcommand{\II}{\mathrm{II}}
\newcommand{\de}{\Delta}
\newcommand{\cl}{\overline}
\newcommand{\spa}{\operatorname{span}}
\newcommand{\RP}{\mathbb{RP}}
\newcommand{\T}{\mathbb T}
\newcommand{\ip}[2]{\langle #1,#2\rangle}
\newtheorem{main}{Theorem}

\newtheorem{theorem}{Theorem}[section]
\newtheorem{lemma}[theorem]{Lemma}
\newtheorem{prop}[theorem]{Proposition}
\theoremstyle{remark}

\allowdisplaybreaks
\hypersetup{pdftitle={Sharp normal curvature bounds for codimension-two immersions in a ball},pdfauthor={Liangqi Duan and Renwen Tian}}
\title[Normal curvature in codimension two]{Sharp normal curvature bounds for\\ codimension-two immersions in a ball}
\author{Liangqi Duan}
\address[Liangqi Duan]{School of Mathematical Sciences, Beijing Normal University, Beijing 100875, China}
\email{202311999051@mail.bnu.edu.cn}

\author{Renwen Tian}
\address[Renwen Tian]{School of Mathematical Sciences, Beijing Normal University, Beijing 100875, China}
\email{renwen.tian@mail.bnu.edu.cn}

\thanks{The authors are listed in alphabetical order and contributed equally to this work.}
\date{December 27, 2026}
\numberwithin{equation}{section}
\begin{document}

\begin{abstract}
Let $X^n$ be a closed connected manifold immersed in a ball of radius $R$ in $\R^{n+2}$, $n\ge2$, with maximum normal curvature $\kappa$. In 2023, Gromov conjectured that $R\kappa\ge\sqrt2$ when $X$ is a product of two spheres. In 2025, he asked whether the same bound holds whenever $X$ is not diffeomorphic to $S^n$.

We answer this question affirmatively and prove Gromov's rigidity conjecture. For nonspherical $X$, equality occurs precisely for finite coverings of equal-radius Clifford products in the boundary sphere. For spheres, $R\kappa\le\sqrt2$ ensures that the immersion and its radial projection are embeddings. Our proof uses inversion to obtain nonnegative sectional curvature.

For nonspherical two-sided hypersurfaces of the unit sphere, the sum of the two first focal radii attains its upper bound $\pi/2$ precisely for Clifford products of arbitrary radii and their finite coverings. The pointwise lower bound $\pi/2$ still implies rigidity for $n\ge3$, but flat Hopf tori disprove the pointwise conjecture for $n=2$.

We also prove $\inf R\kappa>\sqrt{12/5}$ for immersions of $S^2\times\T^2$ in $\R^6$.
\end{abstract}
\maketitle

\section{Introduction}

If a closed manifold is immersed in a ball of radius $R$, how much must its geodesics bend in the ambient space? Gromov \cite{r7,r8} asked how the answer depends on the topology of the manifold and the codimension of the immersion.

Let $f\colon X^n\to\R^N$ be a smooth immersion of a closed connected manifold, $n\ge2$. For a fixed center $o$ write
\[
 R=\max_X|f-o|,\qquad
 \kappa(x)=\max_{|v|_g=1,\ v\in T_xX}|\II_f(v,v)|,\qquad
 \kappa=\max_X\kappa(x),
\]
where $g$ is the induced metric and $\II_f$ the second fundamental form. For a unit speed geodesic $\gamma$ we have $(f\circ\gamma)''=\II_f(\dot\gamma,\dot\gamma)$. Thus $\kappa$ is the largest curvature attained by the images of these geodesics.

The product $R\kappa$ is invariant under scaling. For $u=|f-o|^2/2$ we have
\[
 \operatorname{Hess}_g u=g+\ip{f-o}{\II_f}.
\]
At a point farthest from $o$, the vector $f-o$ is normal and $\operatorname{Hess}_g u\le0$. Hence $1\le-\ip{f-o}{\II_f(v,v)}\le R\kappa$ for every unit tangent vector $v$ there. A round sphere of radius $R$ realizes equality. How much can one improve this bound if one excludes spheres?

In arbitrary codimension Petrunin proved the sharp bound $R\kappa\ge\sqrt{3n/(n+2)}$ for tori, attained in sufficiently high dimension \cite{r10}. He also showed that $X$ is homeomorphic to a sphere if $R\kappa<\sqrt{4/3}$, a threshold attained by the Veronese surface \cite{r11}. Chodosh and Li \cite[Proposition~2 and Theorem~5]{r2} proved the differentiable sphere theorem at the same strict bound and constructed a conformal metric of positive sectional curvature for $R\kappa<\sqrt{3/2}$. In dimension three, Chow and Wan \cite{r4} showed that the only orientable possibilities for $R\kappa\le\sqrt{3/2}$ are $S^3$, $\RP^3$ and $S^2\times S^1$.

In codimension two, we consider the product $S^j(a)\times S^{n-j}(b)\subset\R^{n+2}$, $1\le j<n$, and at $(x_1,x_2)$ write $\nu_1=(x_1/a,0)$ and $\nu_2=(0,x_2/b)$ for the outward unit normals of the two factors. For a unit tangent vector $v=(v_1,v_2)$ we have
\[
 \II_f(v,v)=-\frac{|v_1|^2}{a}\nu_1-\frac{|v_2|^2}{b}\nu_2,
 \qquad |v_1|^2+|v_2|^2=1.
\]
As $v$ varies, the curvature vector describes the line segment joining $-\nu_1/a$ to $-\nu_2/b$. Its length is greatest at an endpoint. Taking $o$ to be the origin gives
\begin{equation}\label{eq:clifford}
 R\kappa=\frac{\sqrt{a^2+b^2}}{\min\{a,b\}}\ge\sqrt2,
 \qquad\text{with equality if and only if }a=b.
\end{equation}
For the two-torus in $\R^4$, Gromov \cite[p.~5]{r7} attributes the lower bound $\sqrt2$ to Petrunin. In his lectures \cite[\S10.D, p.~36 and footnote~33]{r8}, Gromov asks whether a closed manifold not diffeomorphic to $S^n$ can be immersed in the unit ball of $\R^{n+2}$ with $\kappa<\sqrt2$. He conjectures that at equality the only such immersions are the equal-radius Clifford products and their coverings.

We prove the bound and the conjectured rigidity. We call $X$ \emph{spherical} if it is diffeomorphic to the standard sphere $S^n$. In the next two theorems $N=n+2$. We make no orientability assumption.

\begin{main}\label{A}
If $X$ is not spherical, then $R\kappa\ge\sqrt2$. Equality holds if and only if, after translating $o$ to the origin and choosing orthogonal coordinates, $f$ is a finite covering of
\[
 S^j(R/\sqrt2)\times S^{n-j}(R/\sqrt2)\subset S^{n+1}(R),\qquad 1\le j<n,
\]
followed by the standard inclusion.
\end{main}

The covering can be nontrivial when one factor is a circle. For a spherical source we obtain an embedding statement, including at the endpoint.
\begin{main}\label{B}
If $X$ is spherical and $R\kappa\le\sqrt2$, then $o\notin f(X)$ and both $f$ and $h=(f-o)/|f-o|$ are embeddings.
\end{main}

When $f(X)$ lies in the unit sphere about $o$, the condition $\kappa\le\sqrt2$ means that the spherical principal curvatures lie in $[-1,1]$. For the open interval $(-1,1)$, the sphere and embedding conclusions follow from Z\"uhlke \cite[Theorem~(0.4)(a),(b)]{r14}: his theorem is stated for oriented hypersurfaces, and it also excludes nonorientable $X$, since the immersion of the orientation double cover, which factors through $X$, would be injective. For a general immersion in the ball, the radial projection involves derivatives of the radial function, so this argument does not apply directly.

There is a related question in which the two sides of a hypersurface play different roles. For a two-sided immersion $f\colon X\to S^{n+1}(1)$ with unit normal $\nu$, let
\[
 f_t=\cos t\,f+\sin t\,\nu .
\]
We write $r_\pm(x)$ for the first $t>0$ at which $d(f_{\pm t})_x$ loses rank, and set $r_\pm=\min_X r_\pm(x)$. The bound on the principal curvatures above says that each of $r_+$ and $r_-$ is at least $\pi/4$. On a Clifford product, varying the radii changes these two numbers but leaves their sum equal to $\pi/2$.

Gromov \cite[\S10.D, pp.~37--38]{r8} conjectured that for a nonspherical two-sided hypersurface in a closed simply connected manifold of sectional curvature at least one, the bound $r_++r_-\ge\pi/2$ implies that the ambient manifold is the unit sphere and the hypersurface is a Clifford product. He proposed the same conclusion under the pointwise bound $r_+(x)+r_-(x)\ge\pi/2$. In the round sphere the global inequality follows from Z\"uhlke's theorem \cite{r14}, and we determine its equality cases.
\begin{main}\label{C}
Let $f\colon X^n\to S^{n+1}(1)$ be a two-sided immersion of a closed connected nonspherical manifold, $n\ge2$. Then $r_++r_-\le\pi/2$. Equality holds precisely when, up to an isometry of the sphere, $f$ is a finite covering of a Clifford product
\[
 S^j(a)\times S^{n-j}(b)\subset S^{n+1}(1),\qquad
 1\le j<n,\quad a,b>0,\quad a^2+b^2=1,
\]
followed by the inclusion.
\end{main}

The minima defining $r_+$ and $r_-$ may occur at different points. It is therefore weaker to impose a lower bound on the sum at each point.
\begin{main}\label{D}
Under the hypotheses of Theorem~\ref{C}, suppose $n\ge3$ and $r_+(x)+r_-(x)\ge\pi/2$ for every $x\in X$. Then $f$ is a finite covering of a Clifford product as in Theorem~\ref{C}.
\end{main}
The dimension restriction is essential. On Pinkall's flat Hopf tori \cite{pinkall} the pointwise sum is always $\pi/2$, while the global sum is strictly smaller for a base curve of nonconstant geodesic curvature (Proposition~\ref{prop:hopf}).

Theorem~\ref{A} also raises a natural question: if a nonspherical $X$ cannot cover a Clifford product, can $R\kappa$ still approach $\sqrt2$? For $S^2\times\T^2$ we prove a uniform gap (Theorem~\ref{biric})
\[
 \inf_{f\colon S^2\times\T^2\looparrowright\R^6} R\kappa>\sqrt{12/5}.
\]

To explain how inversion enters the proof of Theorem~\ref{A}, let us return to the product of two spheres. The segment joining $-\nu_1/a$ to $-\nu_2/b$ lies entirely in the quadrant spanned by $-\nu_1$ and $-\nu_2$. Suppose that for a general immersion in codimension two we could find such a quadrant at each point. Taking the unit normals along its edges, we would obtain two positive semidefinite shape operators. The Gauss equation would then give nonnegative sectional curvature, allowing us, for $n\ge3$, to apply the classification of Florit and Ziller \cite{r5} in codimension two.

The difficulty is that, after we set $o=0$ and $R=1$, the bound $\kappa\le\sqrt2$ controls the lengths of the curvature vectors but gives us no such control on their directions. At a fixed point they lie in a disk about the origin in the normal plane. To move a disk of radius $a$ into the quadrant $\{(s,t):s\ge |t|\}$ by translating it along the positive horizontal axis, we must move its center a distance of at least $\sqrt2\,a$. Inversion provides just such a translation. Indeed, up to a reflection, the curvature vectors of $F=f/|f|^2$ are
\[
 |f|^2\II_f(v,v)+2f^\perp,\qquad |v|_g=1 .
\]
The disk now has radius $|f|^2\kappa(x)$ and its center has moved a distance $2|f^\perp|$. This is far enough, since the radial estimate of Chodosh and Li \cite[Lemma~12]{r2} gives $|f^\perp|\ge |f|^2$.

The last inequality is strict wherever $|f|<1$, so both shape operators are positive definite there. Since inversion preserves the codimension, we can apply the classification above to $F$ when $n\ge3$. For $X$ nonspherical it follows that every nonzero tangent vector lies in a plane of zero sectional curvature. Hence $|f|\equiv1$. The same flat planes imply that the shape operator $A$ in the sphere satisfies $A^2=I$. Choosing a local unit normal $\nu$ in the sphere and writing $f$ as the sum of $(f-\nu)/2$ and $(f+\nu)/2$, we recover the two factors by the constant rank theorem.

For nonspherical surfaces other than $\RP^2$, Gauss--Bonnet gives the same conclusion about flat planes, whereas it is not known whether $\RP^2$ admits an isometric immersion in $\R^4$ with nonnegative curvature \cite[p.~629]{r5}. To exclude $\RP^2$ we instead compare geodesic arcs of length $\pi/\sqrt2$ with a semicircle of radius $1/\sqrt2$, showing that the radial directions at their endpoints make an angle of at least $\pi/2$. Equality on a single arc determines the immersion. Otherwise, the radial projection $h$ embeds a disk about each point into a hemisphere. Either $h$ maps the boundary of some disk to a set containing antipodal points, in which case $h$ is an embedding, or the boundaries distinguish the two unit normals of $h$, orienting $X$; in the latter case they also let us rule out double points in Theorem~\ref{B}.

Section~\ref{sec:inversion} gives the inversion argument together with a criterion independent of the enclosing radius (Theorem~\ref{thm:pointwise}). Section~\ref{sec:disks} completes the proof of Theorem~\ref{A} and proves Theorem~\ref{B}. In Section~\ref{sec:focal} we deduce Theorem~\ref{C} by moving to the parallel hypersurface with equal focal radii, while for Theorem~\ref{D} the Gauss equation turns the pointwise hypothesis into nonnegative sectional curvature. Section~\ref{sec:gap} illustrates the necessity of codimension two with the Veronese surface and Proposition~\ref{twist}, then proves Theorem~\ref{biric} by estimating bi-Ricci curvature.

\section{Inversion and flat planes}\label{sec:inversion}

We translate and rescale so that $o=0$ and $R=1$, and put $r=|f|$, $N=f^\perp$ and $p=|N|$. For the disk in the introduction to fit in a quadrant we need $2p\ge\sqrt2\,r^2\kappa(x)$, so when $\kappa\le\sqrt2$ it suffices to show that $p\ge r^2$. We prove the following radial estimate of Chodosh and Li \cite[Lemma~12]{r2} by following the gradient flow of $r^2/2$; it refines Petrunin's angle estimate \cite[Lemma~4.1]{r10}.
\begin{lemma}\label{radial}
If $\kappa\le k<2$, then
\begin{equation}\label{eq:radial}
 p\ge 1-\tfrac k2(1-r^2)
 =r^2+(1-\tfrac k2)(1-r^2)>0.
\end{equation}
\end{lemma}
\begin{proof}
Let $u=r^2/2$ and $T=\nabla u$. Since $du(V)=\ip f{df(V)}$, we have $df(T)=f^\top$, and differentiating $f=df(T)+N$ and taking normal parts gives
\[
 \nabla^\perp_VN=-\II_f(V,T).
\]
We compare the rates of change of $p$ and $ku$ along $T$, putting $p_\epsilon=(p^2+\epsilon^2)^{1/2}$ for $\epsilon>0$ to allow for zeros of $p$, and obtain
\[
 T(p_\epsilon)=-\frac{\ip{\II_f(T,T)}N}{p_\epsilon}
 \le k|T|^2=kT(u).
\]
Therefore $p_\epsilon-ku$ is nonincreasing along each integral curve of $T$, and letting $\epsilon\downarrow0$ gives the same conclusion for $p-ku$.

Suppose first that $T(x)\ne0$, and let $\gamma$ be the integral curve with $\dot\gamma=T(\gamma)$ and $\gamma(0)=x$, which is defined for all $t\ge0$ by compactness. Along $\gamma$ we have $(u\circ\gamma)'=|T|^2$, so $u$ is strictly increasing; since $u\le1/2$,
\[
 \int_0^\infty |T(\gamma(t))|^2\,dt
 =\lim_{t\to\infty}u(\gamma(t))-u(x)<\infty .
\]
We may therefore choose $t_i\to\infty$ with $|T(\gamma(t_i))|\to0$, and passing to a subsequence gives $\gamma(t_i)\to y$ with $T(y)=0$ and hence $p(y)=r(y)$.

We claim that $r(y)\ge1/k$. Otherwise $\operatorname{Hess}u=g+\ip f{\II_f}\ge(1-kr)g$ would make $y$ a strict local minimum of $u$, contrary to $\gamma(t_i)\to y$ with $u(\gamma(t_i))<u(y)$. Since $s-ks^2/2$ is decreasing on $[1/k,1]$, we obtain
\[
 p(x)-ku(x)\ge p(y)-ku(y)
 =r(y)-\tfrac k2r(y)^2\ge1-\tfrac k2 .
\]
At a critical point $x$ with $r(x)\ge1/k$ the estimate follows directly from $p(x)=r(x)$. At every other critical point the Hessian of $u$ is positive definite. Such points are isolated, so \eqref{eq:radial} follows there by continuity.
\end{proof}

Suppose now that $\kappa\le\sqrt2$. Taking $k=\sqrt2$ in \eqref{eq:radial} gives
\[
 r\ge p\ge r^2+(1-1/\sqrt2)(1-r^2)>0.
\]
In particular $f$ misses the origin and the position vector is nowhere tangent, so the radial projection $h=f/r$ is an immersion: if $dh(v)=0$, then $df=h\,dr+r\,dh$ shows that $df(v)$ is a multiple of $f$, hence $df(v)=0$. Choosing a local unit normal $\nu$ to $h$ in the sphere, we see from the same formula that $\nu$ is normal to $f$. Since $\nu\perp f$, the vectors $\xi=N/p$ and $\nu$ form an orthonormal normal frame for $f$.

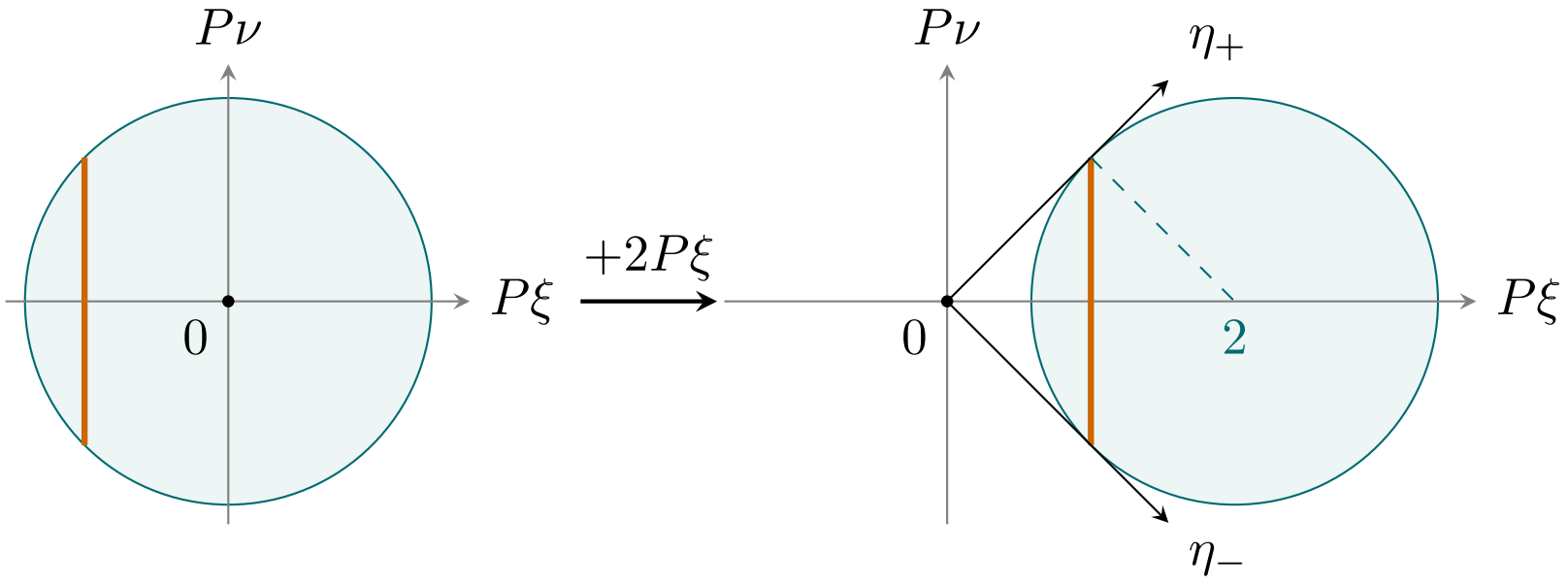
\begin{figure}[ht]
\centering
\begin{tikzpicture}[scale=.98,>=stealth,font=\small]
\foreach \x/\a in {0/0,5/2}{
\begin{scope}[shift={(\x,0)}]
\draw[sea,fill=sea!7] (\a,0) circle (1.414214);
\draw[gray,->] (-1.55,0)--({\a+1.68},0) node[right,black]{$P\xi$};
\draw[gray,->] (0,-1.55)--(0,1.65) node[above,black]{$P\nu$};
\draw[orange!80!black,very thick] ({\a-1},-1)--({\a-1},1);
\fill (0,0) circle (1.2pt) node[below left]{$0$};
\end{scope}}
\draw[->,thick] (2.45,0)--(3.4,0) node[midway,above]{$+2P\xi$};
\draw[->] (5,0)--(6.54,1.54) node[above right]{$\eta_+$};
\draw[->] (5,0)--(6.54,-1.54) node[below right]{$\eta_-$};
\draw[dashed,sea] (6,1)--(7,0) node[below]{$2$};
\end{tikzpicture}
\caption{After division by $p$, the translation in \eqref{eq:inversion} moves the disk of radius $\sqrt2$ into a quadrant. The orange segment for an equal-radius Clifford product meets both edges.}\label{fig:quadrant}
\end{figure}

We consider the inversion $F=f/r^2$ and let $P=I-2h\otimes h$ be reflection in $h^\perp$. Since $dr=\ip h{df}$, we have
\[
 dF=r^{-2}P\,df,\qquad g_F=r^{-4}g,\qquad N_xF=P(N_xf).
\]
To compute the curvature vectors after inversion, take a unit speed $g$-geodesic $\gamma$ starting at $x$ with velocity $v$ and write $Y=f\circ\gamma$, $Z=F\circ\gamma$. Along $\gamma$ we have
\[
 Z'=r^{-2}PY',\qquad
 Z''=(r^{-2})'PY'+r^{-2}(P'Y'+PY'').
\]
The first term in $Z''$ is tangent to $F$. Using $h=Y/r$, $|Y'|=1$, $Ph=-h$ and $Ph'=h'$, we find
\[
 PP'Y'=-2\ip h{Y'}h'+2\ip{h'}{Y'}h
 =\frac{2}{r^2}\big(Y-\ip Y{Y'}Y'\big).
\]
At $t=0$ we have $Y''=\II_f(v,v)$, while the projection of $Z''$ onto $N_xF$ is $\II_F(v,v)$. Reflecting $Z''$ and projecting onto $N_xf$ therefore gives
\[
 P\II_F(v,v)=r^{-2}\II_f(v,v)+2r^{-4}N.
\]
Putting $e=r^2v$, we have $|e|_{g_F}=1$ and
\begin{equation}\label{eq:inversion}
 \II_F(e,e)=P\big(r^2\II_f(v,v)+2N\big).
\end{equation}
We write $\II_f(v,v)=a\xi+b\nu$. In the frame $\{P\xi,P\nu\}$ for $F$, formula \eqref{eq:inversion} gives the change in coordinates of the curvature vector
\[
 (a,b)\longmapsto (2p+r^2a,r^2b).
\]
Since $a^2+b^2\le\kappa(x)^2$, the new vectors lie in the disk of radius $r^2\kappa(x)$ centered at $(2p,0)$. Here we use the radial estimate again. The inequality $p\ge r^2$ gives
\[
 2p\ge 2r^2\ge\sqrt2\,r^2\kappa(x).
\]
The center is at distance $\sqrt2\,p$ from each ray in the directions $\eta_\pm=P(\xi\pm\nu)/\sqrt2$. This is at least the radius of the disk, so the disk lies in the quadrant they span (Figure~\ref{fig:quadrant}).

We use the convention $\ip{A_\eta v}{w}=\ip{\II(v,w)}\eta$. Taking inner products of \eqref{eq:inversion} with $\eta_\pm$, we find for the shape operators $B_\pm$ of $F$ in these directions
\begin{equation}\label{eq:shape}
 B_\pm\ge(\sqrt2p-r^2\kappa(x))I,\qquad
 B_++B_-\ge\sqrt2(2p-r^2\kappa(x))I.
\end{equation}

For a $g_F$-orthonormal basis $e_1,e_2$ of a plane $\sigma$, the Gauss equation reads
\[
 K_F(\sigma)=\sum_{\alpha=\pm}\det
 \big[g_F(B_\alpha e_i,e_j)\big]_{i,j=1}^2.
\]
The two determinants are those of the quadratic forms of $B_\pm$ restricted to $\sigma$. By \eqref{eq:shape}, the two operators are positive semidefinite and their sum is positive definite. Hence $K_F(\sigma)\ge0$. Moreover, if $r<1$, then \eqref{eq:radial} gives the strict inequality $p>r^2$, so both operators are positive definite. The same holds if $\kappa(x)<\sqrt2$.

Thus one flat plane at each point would suffice to show that $r\equiv1$. To find the two spherical factors, we shall also need to know which tangent vectors lie in such planes.
\begin{lemma}\label{split}
Suppose a closed connected nonspherical manifold is isometrically immersed in $\R^{n+2}$ with nonnegative sectional curvature. Assume $n\ge3$, or $n=2$ and $\chi(X)\le0$. Every nonzero tangent vector belongs to a plane of zero sectional curvature. If the shape operators $B_\pm$ in an orthonormal normal frame are positive semidefinite with positive definite sum, then
\begin{equation}\label{eq:split}
 T_xX=\ker B_+\oplus\ker B_-,\qquad \ker B_\pm\ne0.
\end{equation}
\end{lemma}
\begin{proof}
For surfaces, Gauss--Bonnet (applied on the orientation double cover if $X$ is nonorientable) gives $K\equiv0$, so every tangent plane is flat. For $n\ge3$, suppose that every plane through some vector $v\ne0$ at $x$ has positive curvature. For a unit vector $w$, the plane spanned by $v$ and $w$ if they are independent, and any plane through $v$ otherwise, contains $w$. Its curvature contributes a strictly positive term to $\operatorname{Ric}_x(w,w)$ while all other terms are nonnegative, so $\operatorname{Ric}_x$ is positive definite. By Florit--Ziller \cite[Corollary~3.6]{r5}, such a manifold with a point of positive Ricci curvature is either diffeomorphic to the standard sphere $S^n$ or isometric to a Riemannian product with both factors of dimension at least two (empty for $n=3$). In such a product, however, every vector $(v_1,v_2)$ lies in the flat mixed plane spanned by $(v_1,0)$ and $(0,v_2)$, where a zero component is replaced by any nonzero vector from the corresponding factor. This contradiction proves the first assertion.

On a flat plane both determinants in the Gauss equation are nonnegative with sum zero, so both vanish. Each compressed form therefore has a null vector, which lies in the kernel of the full operator because the operator is semidefinite. The two null vectors are independent, since a common one would be a null vector of the positive definite sum, and so they span the plane. Applying this to a flat plane through each tangent vector shows that $\ker B_+$ and $\ker B_-$ are nonzero and together span $T_xX$, and they meet only in zero, again by positivity of the sum. This proves \eqref{eq:split}.
\end{proof}
\begin{prop}\label{prop:nonrp2}
Theorem~\ref{A} holds unless $X$ is diffeomorphic to $\RP^2$.
\end{prop}
\begin{proof}
Suppose $X$ is nonspherical and $R\kappa\le\sqrt2$, and normalize as above. By the classification of closed surfaces, every nonspherical surface other than $\RP^2$ has $\chi\le0$, so Lemma~\ref{split} applies to $F$ in all the cases under consideration. By \eqref{eq:shape} and \eqref{eq:radial},
\[
 B_\pm\ge\big(\sqrt2p-r^2\kappa(x)\big)I
 \ge\big[(\sqrt2-1)(1-r^2)+r^2(\sqrt2-\kappa(x))\big]I .
\]
Since $B_\pm$ have nonzero kernels at every point and both terms in brackets are nonnegative, both terms must vanish, giving $r\equiv1$ and $\kappa(x)\equiv\sqrt2$; in particular the whole image lies on the unit sphere.

Now $F=f=h$. If $A$ denotes the shape operator of $f$ in the sphere with respect to $\nu$, then
\[
 \II_f(U,V)=-g(U,V)f+g(AU,V)\nu,
 \qquad D_U\nu=-df(AU).
\]
The radial term comes from differentiating $\ip{df(V)}f=0$. Since $\eta_\pm=(-f\pm\nu)/\sqrt2$, we have $B_\pm=(I\pm A)/\sqrt2$, and \eqref{eq:split} gives
\[
 T_xX=\ker(A-I)\oplus\ker(A+I).
\]
In particular $A^2=I$ and both eigenspaces are nonzero.

Around each point we choose a connected chart $U_\alpha$ with unit spherical normal $\nu_\alpha$ and shape operator $A_\alpha$, and put
\[
 f_\alpha^\pm=\tfrac12(f\mp\nu_\alpha),\qquad E_\alpha^\pm=\ker(A_\alpha\mp I).
\]
The summands of $f=f_\alpha^++f_\alpha^-$ are orthogonal and have length $1/\sqrt2$, and since $df_\alpha^\pm=df\circ(I\pm A_\alpha)/2$ we have $\ker df_\alpha^\pm=E_\alpha^\mp$. The smooth projections $(I\pm A_\alpha)/2$ have constant ranks, say $j_\alpha$ and $n-j_\alpha$, so by the constant rank theorem we may shrink $U_\alpha$ so that the two images are embedded submanifolds. The differential of $(f_\alpha^+,f_\alpha^-)$ into their product is injective since the kernels are complementary. The target has dimension $n$, so by the inverse function theorem we may shrink $U_\alpha$ further to obtain a diffeomorphism onto a product $M_\alpha^+\times M_\alpha^-$ of open subsets of the images.

Thus every vector of $M_\alpha^+$ is orthogonal to every vector of $M_\alpha^-$. Their spans $V_\alpha^\pm=\spa M_\alpha^\pm$ can be recovered at \emph{any} $x\in U_\alpha$ by
\[
 V_\alpha^\pm
 =\R f_\alpha^\pm(x)\oplus^\perp (df_\alpha^\pm)_x(T_xX)
 =\R f_\alpha^\pm(x)\oplus^\perp df_x(E_\alpha^\pm(x)).
\]
Indeed, each span contains the indicated position vector and tangent space, which are orthogonal since $|f_\alpha^\pm|$ is constant. Their dimensions give the bounds $\dim V_\alpha^+\ge j_\alpha+1$ and $\dim V_\alpha^-\ge n-j_\alpha+1$. Both are sharp since $V_\alpha^+\perp V_\alpha^-$ in $\R^{n+2}$.

On each connected component $W$ of $U_\alpha\cap U_\beta$, the two unit normals to the hypersurface satisfy $\nu_\beta=\varepsilon_{\alpha\beta}\nu_\alpha$, where $\varepsilon_{\alpha\beta}=\ip{\nu_\alpha}{\nu_\beta}\in\{1,-1\}$ is constant by continuity. Accordingly, $f_\beta^\pm=f_\alpha^\pm$ on $W$ for sign $+1$ and $f_\beta^\pm=f_\alpha^\mp$ for sign $-1$, and since $W$ is open the same identities hold for their differentials. Applying the formula above in both charts at a common point $x\in W$ gives
\[
 (V_\beta^+,V_\beta^-)=
 \begin{cases}
 (V_\alpha^+,V_\alpha^-),&\varepsilon_{\alpha\beta}=1,\\
 (V_\alpha^-,V_\alpha^+),&\varepsilon_{\alpha\beta}=-1.
 \end{cases}
\]
Hence $\mathcal V(x)=\{V_\alpha^+,V_\alpha^-\}$ for $x\in U_\alpha$ is a well-defined, locally constant unordered pair. Since $X$ is connected, we obtain a fixed orthogonal splitting $\R^{n+2}=V_1\oplus^\perp V_2$ with $\mathcal V(x)=\{V_1,V_2\}$ everywhere.

Both projections of $f$ onto these fixed spaces have length $1/\sqrt2$, so $f$ maps into the product $P$ of the corresponding spheres, which is connected because both factors have positive dimension. Since $\dim P=n$ and $X$ is compact, $f\colon X\to P$ is a proper local diffeomorphism, hence a finite covering. The converse follows from \eqref{eq:clifford}.
\end{proof}

Returning to Figure~\ref{fig:quadrant}, we see that the disk fits in the quadrant after inversion as soon as $2p\ge\sqrt2\,r^2\kappa(x)$. If we take this as our hypothesis, we still obtain the splitting into the two kernels, but the radial estimate used above to show that $r\equiv1$ is no longer available. We use the maximum principle to show that $r$ is constant.
\begin{theorem}\label{thm:pointwise}
Let $f:X^n\to\R^{n+2}\setminus\{0\}$ be a smooth immersion of a closed connected nonspherical manifold, with $n\ge3$ or $n=2$ and $\chi(X)\le0$. If
\begin{equation}\label{eq:pointbound}
 |f|^2\kappa(x)\le\sqrt2|f^\perp|\quad(x\in X),
\end{equation}
then $|f|$ is constant and $f$ covers an equal-radius Clifford product centered at zero.
\end{theorem}
\begin{proof}
Without assuming $\kappa\le\sqrt2$, we first check that $p$ does not vanish. Differentiating gives $d(p^2)(V)=-2\ip{\II_f(V,f^\top)}{f^\perp}$, identifying $f^\top$ with its preimage. The norm of each unit-normal shape operator is at most $\kappa(x)$, so by \eqref{eq:pointbound}
\[
 |\nabla p^2|\le2\kappa(x)pr\le2\sqrt2\,p^2/r
\]
wherever $p>0$. At a maximum point of $r$ the position vector is normal, so $p=r>0$ there, and since $\min r>0$ the function $\log p^2$ has bounded gradient on $\{p>0\}$. Integrating along paths from such a point we see that $p$ cannot reach zero, so $p>0$ everywhere. By \eqref{eq:pointbound} the two bounds in \eqref{eq:shape} now yield semidefinite operators with positive definite sum, so $F$ is nonnegatively curved and Lemma~\ref{split} applies.

To recover the radius, put $\phi=|F|^2/2$. For a $g_F$-unit vector $e\in\ker B_\pm$, the curvature vector $\II_F(e,e)$ lies in the disk with center $2pP\xi$ and radius $\sqrt2p$ by \eqref{eq:inversion} and \eqref{eq:pointbound}, and on the line through the origin perpendicular to $\eta_\pm$. This line is tangent to the disk, so $\II_F(e,e)$ is the point of tangency, and
\[
 \II_F(e,e)=pP(\xi\mp\nu),\qquad
 \operatorname{Hess}_{g_F}\phi(e,e)=1+\ip{F}{\II_F(e,e)}=1-p^2/r^2 .
\]
The $g_F$-orthogonal projections $\Pi_\pm$ onto the kernels are locally smooth, since both kernel dimensions are upper semicontinuous with constant sum by \eqref{eq:split}. Their sum is globally smooth, as changing the normal sign only exchanges them, and it is positive definite since a vector orthogonal to both kernels is zero. Thus, viewing the Hessian as an endomorphism,
\[
 \operatorname{tr}\big((\Pi_++\Pi_-)\operatorname{Hess}_{g_F}\phi\big)=n(1-p^2/r^2)\ge0.
\]
The left-hand side is an elliptic operator with smooth coefficients applied to $\phi$, so the strong maximum principle makes $\phi$ constant. Then $r$ is constant, $p=r$, and \eqref{eq:pointbound} becomes $r\kappa(x)\le\sqrt2$, so Proposition~\ref{prop:nonrp2} applies after rescaling to $r\equiv1$.
\end{proof}

Without the topological hypothesis (for instance, on spheres), \eqref{eq:pointbound} is strictly weaker than $R\kappa\le\sqrt2$. For an example displaced within its own $(n+1)$-plane, let $e$ be a unit vector in that plane, take $x\in S^n$, and set
\[
 f_\epsilon(x)=(1-\epsilon\psi(x))x+(\sqrt2-1)e,
\]
where $0\le\psi\le1$ is smooth, supported in $x\cdot e<-1/2$ and equal to one near $-e$. At $\epsilon=0$ the margin $\sqrt2p-r^2$ equals $(2-\sqrt2)(\sqrt2-1)(1-x\cdot e)$, which is strictly positive on the compact support of $\psi$, so \eqref{eq:pointbound} persists for small positive $\epsilon$ by smooth dependence. Yet $R=\sqrt2$ and $\kappa\ge(1-\epsilon)^{-1}$, so $R\kappa>\sqrt2$. It remains open whether \eqref{eq:pointbound} alone excludes $\RP^2$ in $\R^4$.

\section{Semicircles and the radial projection}\label{sec:disks}

The only case left by Proposition~\ref{prop:nonrp2} is $\RP^2$, where $\chi(\RP^2)>0$, so Gauss--Bonnet no longer implies that the inverted metric is flat. We consider instead the radial projection $h\colon\RP^2\to S^3$; if we can choose a continuous unit normal to $h$ in $S^3$, the orientation of $S^3$ will induce an orientation on $\RP^2$, a contradiction.

For this purpose we return to the original metric $g$ and write $d$ for its distance; since the argument will also prove Theorem~\ref{B}, we keep $n\ge2$.

As before, $o=0$, $R=1$ and $\kappa\le\sqrt2$. We write $\rho=1/\sqrt2$, $L=\pi\rho$ and $h_x=h(x)$, and call a unit speed geodesic segment a \emph{critical semicircle} if its image has the form
\begin{equation}\label{eq:semicircle}
 Y(t)=\rho(y+u\cos(t/\rho)+v\sin(t/\rho)),\quad 0\le t\le L,\quad
 y,u,v\ \text{orthonormal}.
\end{equation}
The segment need not minimize distance. The significance of $L$ is that a semicircle of radius $\rho$ has chord $\sqrt2$, the distance between orthogonal unit vectors. We give the comparison and its equality case together. See also \cite[Propositions~2.2, 2.3, 3.4 and~3.5]{r9} and \cite[\S7]{r8}.

\begin{lemma}\label{short}
A unit speed geodesic image of length $\ell\le L$ has chord at least $2\rho\sin(\ell/(2\rho))$. If $d(a,b)=L$ then $h_a\cdot h_b\le0$, with equality only along a critical semicircle. For $d(a,b)<L$,
\begin{equation}\label{eq:support}
 |\operatorname{pr}_{N_af}(f(b)-f(a))|\le |f(b)-f(a)|^2/(2\rho).
\end{equation}
Under the same distance restriction, for every unit normal $N$ at $a$, the point $f(b)$ is outside or on the sphere of radius $\rho$ centered at $f(a)+\rho N$. Contact for $b\ne a$ forces every minimizing segment to map to a circular arc about this center.
\end{lemma}
\begin{proof}
For a unit speed geodesic image $Y$ on $[0,\ell]$, $\ell\le L$, the tangent curve $Y'$ moves on the unit sphere with speed $|Y''|\le1/\rho$, so the spherical distance of $Y'(t)$ to $Y'(\ell/2)$ is at most $|t-\ell/2|/\rho\le\pi/2$. Integrating the projection on this middle tangent, we obtain
\[
 |Y(\ell)-Y(0)|\ge2\rho\sin(\ell/(2\rho)).
\]
At $\ell=L$, equality requires equality of the continuous pointwise projections, so each half of the tangent curve minimizes spherical distance with speed $1/\rho$. The velocities of the two halves agree at their junction by smoothness, so the tangent curve runs along a single great circle, and integration gives a planar semicircle.

Now let $d(a,b)=L$ and consider a minimizing segment. Its chord is at least $2\rho=\sqrt2$, while $|f(b)-f(a)|^2\le2-2r(a)r(b)\,h_a\cdot h_b$ because $r\le1$, hence $h_a\cdot h_b\le0$. If $h_a\cdot h_b=0$, both radii equal one and the chord estimate is sharp, so the segment maps to a semicircle. The center and half difference of its endpoints are orthogonal of length $\rho$. The initial tangent is perpendicular to the chord because the arc is a semicircle, and to $f(a)$ because $r$ is maximal there. Thus the semicircle is critical in the sense of \eqref{eq:semicircle}.

For the support estimate let $o_N=f(a)+\rho N$ for a unit normal $N$ at $a$. Along a minimizing segment to $b$ with $0<\ell=d(a,b)<L$ we set $q=(|Y-o_N|^2-\rho^2)/2$. Then $q(0)=q'(0)=0$, and expanding the square one checks that
\[
 q''+\rho^{-2}q=\frac{|Y-o_N+\rho^2Y''|^2}{2\rho^2}+
 \frac{1-\rho^2|Y''|^2}{2}\ge0 .
\]
By variation of parameters and the initial conditions,
\[
 q(\ell)=\rho\int_0^\ell\sin((\ell-t)/\rho)
 \big(q''(t)+\rho^{-2}q(t)\big)\,dt\ge0,
\]
since $\sin((\ell-t)/\rho)>0$ for $0<t<\ell<L$. If $q(\ell)=0$, the integrand vanishes in the interior, so $Y-o_N+\rho^2Y''=0$ everywhere and $Y$ is a circular arc of radius $\rho$ about $o_N$. This applies separately to every minimizing segment. Finally $q(\ell)\ge0$ says that $2\rho\ip{f(b)-f(a)}N\le|f(b)-f(a)|^2$, and maximizing over $N$ gives the projection estimate \eqref{eq:support}. All these arguments apply on connected finite covers with the lifted metric.
\end{proof}

We first treat equality. At the endpoints of a critical semicircle, both the direction of the center and the diameter are normal, so in codimension two they span the whole normal plane at either end. Since a change of center along the diameter has opposite signs at the two ends, comparing with a supporting sphere at each end shows that this component vanishes.
\begin{prop}\label{arc}
If a critical semicircle exists, $f$ either covers a product as in Theorem~\ref{A} or embeds $X$ onto a round sphere $c_0+\rho S(V)$, where $V$ is an $(n+1)$-plane, $c_0\perp V$, $|c_0|=\rho$ and $S(V)$ is the unit sphere in $V$.
\end{prop}
\begin{proof}
To choose a unit normal $\nu$ of $h$ globally, we pass to a connected component $M$ of its unit normal double cover, which is compact and covers $X$. Using the lifted metric, we keep the notation $f,h$ and lift the given semicircle to $M$. After defining two smooth choices of center, we show for each choice and each unit vector $u$ that the union $O_u$ of the interiors of critical semicircles with endpoint radius directions $\pm u$ is open, and relatively closed away from points with radius direction $\pm u$. We then show that the center at each point of $O_u$ is orthogonal to the radius direction at nearby points, which gives local products that we continue over all of $M$.

At a point of the semicircle the position vector is the sum of the center and a radius, each of length $\rho$. At an arbitrary point we seek decompositions $f=\rho(y+z)$ with $|y|=|z|=1$ and $z$ normal to $f$. There are two smooth choices, labelled by the sign in
\begin{equation}\label{eq:centers}
 z=c\xi\pm\sqrt{1-c^2}\nu,\qquad c=\frac{r^2}{2\rho p}\le\rho,\qquad y=f/\rho-z.
\end{equation}
Here $|f/\rho-z|=1$ is equivalent to $\ip fz=r^2/(2\rho)$, and $p\ge r^2$ ensures $c\le\rho<1$. At $r=1$ the vectors $y$ and $z$ are orthogonal and changing the sign exchanges them. For either choice in \eqref{eq:centers} the sphere of radius $\rho$ centered at $\rho y(a)=f(a)-\rho z(a)$ supports the immersion in the sense of Lemma~\ref{short}. Expanding $|f(b)-\rho y(a)|^2\ge\rho^2$ gives
\begin{equation}\label{eq:supportcenter}
 f(b)\cdot y(a)\le \rho r(b)^2\le\rho\quad(d(a,b)<L).
\end{equation}
On a critical semicircle the radius is normal, since it is parallel to the acceleration. The constant center thus corresponds to one of our two choices throughout the arc. Conversely, fix a label and suppose that $r(a)=1$, $y(a)=y(b)$ and $0<d(a,b)<L$. Then $f(b)\cdot y(a)=\rho r(b)^2$, so the first inequality in \eqref{eq:supportcenter} is sharp. Every minimizing segment from $a$ to $b$ maps to a circular arc about $\rho y(a)$. Its initial radius and tangent are perpendicular to $y(a)$, so $r=1$ along the arc. The two possible centers are distinct, hence the label stays fixed.

We fix a label and a unit vector $u$, and let $O_u$ be the union of the interiors of critical semicircles with that center label and with initial and final radius directions $u$ and $-u$. A point $x$ belongs to $O_u$ exactly when $z(x)\ne\pm u$ and there exist $a_+,a_-\in M$ such that
\[
 d(x,a_\pm)<L,\quad r(a_\pm)=1,\quad
 y(a_\pm)=y(x),\quad z(a_\pm)=\pm u.
\]
Necessity follows by taking the endpoints. Conversely, the preceding observation gives two circular arcs from $a_\pm$ to $x$ with the same center. Their radius directions follow the short great-circle arcs from $\pm u$ to $z(x)$, so
\[
 d(x,a_\pm)=\rho\arccos(\pm u\cdot z(x)).
\]
Their outgoing tangents at $x$ are opposite, first in the image and then on $M$ by injectivity of $df_x$. Geodesic uniqueness joins the arcs into a critical semicircle. This criterion also shows that $O_u$ is relatively closed away from $z=\pm u$. Indeed, for a converging sequence in $O_u$, compactness gives a subsequence of both endpoints converging in $M$, and the distance formula keeps both limiting distances below $L$ away from the poles.

We claim that $O_u$ is open. Given $x\in O_u$ with endpoints $a_\pm$ and $x'$ near $x$, the normal plane at either endpoint is $\spa\{y(x),u\}$, so at $a=a_\pm$ we may write
\[
 w=y(x')=Ay(x)+Bz(a)+\tau,\qquad \tau\in df_a(T_aM).
\]
Since $z(a_\pm)=\pm u$, only $B$ changes sign between the two endpoints, and $A>0$ since $w$ is close to $y(x)$. We test \eqref{eq:supportcenter} at $x'$ on a point reached from $a$ in the tangential direction of $w$, and we put $\gamma=\arcsin |\tau|$. From $a$ we follow a unit speed geodesic with image $Y$ for length $\rho\gamma$ in image direction $T=\tau/|\tau|$, taking the constant path if $\tau=0$. Both paths stay within $L$ of $x'$ since $d(a,x')+\rho\gamma<L$ for $x'$ sufficiently close. For $\tau\ne0$ the initial tangent $T$ makes the angle $\pi/2-\gamma$ with $w$ and turns with speed at most $1/\rho$, so at time $t$ the tangent makes angle at most $\pi/2-\gamma+t/\rho$ with $w$. Consequently
\[
 (Y(\rho\gamma)-Y(0))\cdot w
 \ge\int_0^{\rho\gamma}\sin(\gamma-t/\rho)\,dt
 =\rho(1-\cos\gamma).
\]
Since $Y(0)=\rho(y(x)+z(a))$ and $\cos\gamma=\sqrt{A^2+B^2}$, \eqref{eq:supportcenter} yields, also for $\tau=0$,
\begin{equation}\label{eq:test}
 \rho\ge Y(\rho\gamma)\cdot w\ge\rho(A+B+1-\sqrt{A^2+B^2}).
\end{equation}

If $B>0$, then $A+B>\sqrt{A^2+B^2}$, a contradiction. Applying this at the other endpoint, where $B$ has the opposite sign, gives $B=0$, and then equality holds throughout \eqref{eq:test}. When $\tau\ne0$ the continuous angle inequality is therefore sharp everywhere. Concatenating the shortest spherical segment from $w$ to $T$ with the tangent curve gives a curve of length at most $\pi/2$ that ends at spherical distance $\pi/2$ from $w$. It is therefore a minimizing segment, and the tangent curve runs along the great circle through $w$ and $T$. Since $w=y(x)\cos\gamma+T\sin\gamma$, integration gives
\[
 Y(t)=\rho(z(a)+y(x)\cos(t/\rho)+T\sin(t/\rho)).
\]
Thus $f(a')=\rho(z(a)+w)$ at the new endpoint $a'$, also for $\tau=0$. Since $B=0$ gives $z(a)\perp w$, we have $r(a')=1$, so $f(a')$ is normal at $a'$. Moreover \eqref{eq:supportcenter} shows that $f\cdot w$ has a local maximum at $a'$, since $d(x',a')<L$. Hence $w$ is normal at $a'$, and so is the unit vector $f(a')/\rho-w=z(a)$, which shows that $w$ is one of the two center directions. Because $d(a,a')\le\rho\gamma\to0$ as $x'\to x$, the other label at $a'$ tends to $z(a)\perp y(x)$, so $y(a')=w$ and $z(a')=z(a)=\pm u$. Since $z(x')\ne\pm u$ by continuity, the two new endpoints satisfy the criterion for $x'\in O_u$. This proves openness.

We now show that the two summands of $f$ vary in fixed orthogonal spaces on a neighborhood $U\subset O_u$, for which it suffices to prove $y(x')\perp z(x)$ for \emph{different} points of $U$. Writing $z(x)=u\cos\theta(x)+v(x)\sin\theta(x)$ with $0<\theta(x)<\pi$ and a unit vector $v(x)\perp u$, we parametrize the semicircle through $x$ by angle so that $P_x(\theta(x))=x$ with image velocity $\rho(-u\sin\theta(x)+v(x)\cos\theta(x))$. Since the initial data at $x$ vary smoothly, the geodesic flow yields a smooth family with
\[
 f(P_x(t))=\rho\big(y(x)+u\cos t+v(x)\sin t\big),\qquad 0\le t\le\pi.
\]
We extend the flow through $0$. The opposite center label $\widehat y(P_x(t))$ equals $u\cos t+v(x)\sin t$ on the semicircle, so its two-sided derivative at zero is $v(x)$. Shrinking $U$, we may assume that $P_{x'}(0)$ and $P_x(t)$ are within $L$ for all $x,x'\in U$ and all small signed $t$. Since $f(P_{x'}(0))=\rho(y(x')+u)$, the inequality \eqref{eq:supportcenter} for the opposite label at $P_x(t)$ gives
\[
 1-(y(x')+u)\cdot\widehat y(P_x(t))\ge0.
\]
At the endpoint $P_{x'}(0)$ we have $r=1$ and hence $y(x')=y(P_{x'}(0))\perp z(P_{x'}(0))=u$, so equality holds at $t=0$. Differentiating at $t=0$ then gives $(y(x')+u)\cdot v(x)=0$, whence $y(x')\perp v(x)$. Thus
\begin{equation}\label{eq:orthogonal}
 y(x')\cdot z(x)=0\qquad (x,x'\in U).
\end{equation}
By \eqref{eq:orthogonal}, $V=\spa y(U)$ and $W=\spa z(U)$ are orthogonal, and $f(U)$ lies in the product $\rho(S(V)\times S(W))$ of their unit spheres, scaled by $\rho$. This product has dimension at most $n$, hence exactly $n$ by immersion, and the image is locally open there. Every nonempty open subpatch projects to nonempty open subsets of $S(V)$ and $S(W)$, which span $V$ and $W$ even when a factor is $0$-dimensional (a single point of $S^0$ spans a line). Hence the ordered pair $(V,W)$ agrees on overlaps.

It remains to continue these local products. We show that every $x\in O_u$ is the midpoint of a critical semicircle, possibly with a different center. If $\dim V>1$, rotate $y(x)$ on a great circle in $S(V)$ while keeping $z$ fixed. Otherwise $\dim W=n+1\ge3$. Keep $y$ fixed and rotate $z(x)$ along a unit tangent in $W$ perpendicular to $u$ and $z(x)$. The new radius direction has scalar product $(u\cdot z(x))\cos t$ with $u$. In either case the prescribed arc, $-\pi/2\le t\le\pi/2$, avoids the poles $z=\pm u$.

Lift this arc near $t=0$ by the local isometry and continue the lifted geodesic by completeness. On the maximal interval about zero where it stays in $O_u$ with the prescribed values of $y$ and $z$, the same holds at the limiting endpoints by continuity and relative closedness away from the poles. At each such endpoint the product chart agrees with a preceding one on their overlap. Uniqueness for the geodesic with the limiting velocity continues the prescribed formula. The interval therefore contains $[-\pi/2,\pi/2]$.

The union $O$ of the sets $O_u$ over both labels and all unit vectors $u$ is open, and by the preceding continuation it equals the set of midpoints of critical semicircles. This set is closed. For convergent midpoints we take a subsequence of their unit tangent data and orthonormal triples converging in the compact unit tangent bundle and Stiefel manifold. Continuous dependence on the full fixed time interval preserves the semicircle formula \eqref{eq:semicircle}. Since a critical semicircle exists, $O=M$. We order every chart by a single global label, swapping factors where necessary. The ordered pair of spaces is then locally constant and hence constant on $M$, and since $M\to X$ is onto, $f(X)$ lies in one connected component of this product. The original $f$ is a local diffeomorphism there by rank, onto by compactness and openness, and a finite covering by properness. If both factors have positive dimension this is a product as in Theorem~\ref{A}. With a zero-dimensional factor the component is a displaced round $n$-sphere of radius $\rho$ in an affine $(n+1)$-plane, centered at distance $\rho$ perpendicular to it, and its connected covering is trivial for $n\ge2$.
\end{proof}

We can now assume that no critical semicircle exists. Lemma~\ref{short} then gives $h_x\cdot h_b<0$ at distance $L$. To understand the part of the hemisphere $h_x\cdot h_b\ge0$ closer to $x$, we need to know its critical points.
\begin{lemma}\label{height}
If $0<d(x,b)<L$ and $h_x\cdot h_b\ge0$, then $h_x\cdot h_b$ has nonzero differential in each variable separately.
\end{lemma}
\begin{proof}
Suppose the differential in $x$ vanishes. Write $c=h_x\cdot h_b\in[0,1]$. Since $h_b$ is orthogonal to $dh_x(T_xX)$, it lies in the plane of $h_x$ and $\nu_x$, so $h_b=ch_x+\sqrt{1-c^2}\nu_x$ after choice of sign. With $r=r(x)$, $s=r(b)$, $p=p(x)$ and $h_x\cdot\xi_x=p/r$, the normal projection of $f(b)-f(x)$ is $(sc-r)(p/r)\xi_x+s\sqrt{1-c^2}\nu_x$, while $|f(b)-f(x)|^2=r^2+s^2-2rsc$. Squaring \eqref{eq:support}, we obtain
\[
 D(c)=p^2(1-sc/r)^2+s^2(1-c^2)-\tfrac12(r^2+s^2-2rsc)^2\le0.
\]
Since $p\le r$, we have $D''=2s^2(p^2/r^2-1-2r^2)<0$. It suffices to examine the endpoints. First,
\[
 D(1)=(r-s)^2\bigl(p^2/r^2-(r-s)^2/2\bigr).
\]
The second factor is positive, since $|r-s|\le1$ and \eqref{eq:radial} gives $p/r\ge\rho r+(1-\rho)/r\ge2\sqrt{\rho(1-\rho)}>1/\sqrt2$. At the other endpoint,
\[
 D(0)\ge(1-\rho+\rho r^2)^2+s^2-(r^2+s^2)^2/2.
\]
The right side is concave in $s^2$, positive at $s=0$ and equal to $(2-\sqrt2)(1-r^2)$ at $s=1$. Thus $D$ is positive on $(0,1)$.

If $c=1$, we must have $r=s$, so $f(b)=f(x)$, contrary to the chord bound. If $c=0$, we must have $r=s=1$. Equality in \eqref{eq:support} then gives a supporting sphere touching at $b$, and the chord has length $2\rho$. By Lemma~\ref{short} the minimizing arc is circular with a diameter as chord, impossible at length less than $L$. Interchanging $x$ and $b$ proves the other assertion.
\end{proof}

\begin{prop}\label{disk}
Suppose there is no critical semicircle. Then
\[
 \de_x=\{b:d(x,b)<L,\ h_x\cdot h_b\ge0\}
\]
is a smoothly embedded closed $n$-disk on which $h$ is an embedding. Its boundary is a full connected component of the zero level, regular at all its points. The disks vary smoothly for $x$ in a neighborhood of any given point.
\end{prop}
\begin{proof}
Fix $x$ and write $H=h_x\cdot h$.

By Lemma~\ref{short}, $h_a\cdot h_b<0$ whenever $d(a,b)=L$. Compactness of $X\times X$ gives a $\delta>0$ such that the same inequality holds for $L-\delta\le d(a,b)\le L$. Thus $\de_x$ is compact and its boundary consists of the zeros of $H$ at distance less than $L$ from $x$. These are regular by Lemma~\ref{height}, so $H$ takes positive values nearby. On each component of $\de_x$ it therefore attains a positive maximum. The same lemma shows that this can happen only at $x$, proving connectedness.

At the unique critical point $x$, the Hessian of $H$ is $-h^*g_S$, where $g_S$ is the round metric. By the Morse lemma, superlevel sets close to the maximum are small disks. The flow of $-\nabla H/|\nabla H|^2$ takes the boundary of such a disk down to the zero level. It cannot enter the distance band above while $H\ge0$. Compactness and the absence of intervening critical points now give a smooth closed disk $\de_x$. Its connected boundary is open and closed in the zero set of $H$.

For $y$ near $x$, the implicit function theorem represents $\partial\de_y$ as a smooth graph over $\partial\de_x$ in a fixed collar. Outside the collar and within distance $L-\delta/2$ of $x$, $|H|$ has a positive lower bound. Points farther away cannot belong to $\de_y$ by the uniform distance bound. Thus membership is unchanged off the collar, and the graphs extend to an isotopy carrying $\de_x$ to $\de_y$.

For injectivity let $b,b'\in\de_x$ with $h_b=h_{b'}$. Since $x\in\de_b$ and $\de_b$ is connected, we can join $x$ to $b$ by a path in $\de_b$. The height for $b'$ equals that for $b$ and so is nonnegative along this path, and by the gap the distance to $b'$, which is less than $L-\delta$ at $x$, cannot reach $L$. At the end of the path $d(b,b')<L$ and $h_b\cdot h_{b'}=1$. Two coincident directions give a maximum of the height $h_b\cdot h$ at $b'$, so its differential vanishes there, and Lemma~\ref{height} gives $b=b'$. Thus $h$ embeds each compact disk.
\end{proof}

We now use the disks to distinguish the two local choices of unit normal.
\begin{prop}\label{orient}
In the absence of a critical semicircle, $X$ is orientable.
\end{prop}
\begin{proof}
Write $E_x=S^{n+1}\cap h_x^\perp$ for the equator orthogonal to $h_x$ and $C_x=h(\partial\de_x)$, an embedded $(n-1)$-sphere in $E_x$. There are two cases.

First suppose that for some $x$ there exist $a,b\in\partial\de_x$ with $h_a=-h_b$ on $C_x$. The heights $h_a\cdot h$ and $h_b\cdot h$ then have the same zero set, which contains $x$, and by Proposition~\ref{disk} the boundaries of $\de_a$ and $\de_b$ are full components of this zero set through $x$. They coincide, and the two disks have disjoint interiors and occupy opposite local sides of the common boundary, so their union is open and closed in $X$. The interiors map to opposite hemispheres and the common boundary is embedded, so $h$ is injective. In particular $h$ is an embedding of a closed hypersurface in $S^{n+1}$, hence two-sided by separation and therefore orientable. Moreover, as the union of two closed $n$-disks glued along their common boundary, $X$ is a topological $n$-sphere (a $2$-sphere when $n=2$, excluding $\RP^2$).

Otherwise $C_x$ and $-C_x$ are disjoint for every $x$. By Jordan separation $E_x\setminus C_x$ has two components, and the connected set $-C_x$ lies in one of them. Let $A_x$ be the other. Its closure $\cl A_x=A_x\cup C_x$ is connected and avoids $-C_x$. Applying the antipodal map, $C_x$ lies in the component of $E_x\setminus(-C_x)$ opposite to $-A_x$, and so does the connected set $\cl A_x$. Since $\cl{(-A_x)}=-A_x\cup(-C_x)$ lies in the complement of that component, $\cl A_x$ misses $\cl{(-A_x)}$, and we set
\begin{equation}\label{eq:band}
 J_x=E_x\setminus(A_x\cup(-A_x)).
\end{equation}
This closed set, used in proving Theorem~\ref{B}, contains $\pm C_x$ and is path connected. A path between two of its points can be taken transverse to $C_x\cup(-C_x)$. Each excursion into $A_x$ or $-A_x$ can be replaced by a path in the connected hypersurface $C_x$ or $-C_x$ through which it enters and leaves ($n\ge2$). In local orthogonal trivializations of the equators, the disjoint hypersurfaces $C_x$ and $-C_x$ move by smooth isotopy by Proposition~\ref{disk}, and extending the velocity in collars we obtain an ambient isotopy of the equator. It carries $A_x$, $-A_x$ and $J_x$ along, as they are defined by the position of $C$ relative to $-C$.

\begin{figure}[ht]
\centering
\begin{tikzpicture}[scale=1.04,font=\small,>=stealth]
\draw[fill=sea!5] (0,0) circle(1.42);
\draw[thick,sea] (-1.23,.71) .. controls (-.7,-.24) and (.7,-.24) .. (1.23,.71);
\draw[->] (0,1.42) -- (0,-1.42);
\node[above] at (0,1.42) {$\nu_x$};
\node[below] at (0,-1.42) {$-\nu_x$};
\node[below right] at (0,0) {$h_x$};
\node[sea] at (-.56,.61) {$h(\de_x)$};
\begin{scope}[xshift=5.6cm]
\fill[sea!15,even odd rule] (0,0) circle(1.6) (0,0) circle(.625);
\draw[sea] (0,0) circle(1.6) (0,0) circle(.625);
\draw[thick,->] (1,0) arc(0:180:1);
\node at (0,0) {$A_x$};
\node at (0,-1.07) {$J_x$};
\node at (1.95,1.1) {$-A_x$};
\node[below] at (1,0) {$w$};
\node[below] at (-1,0) {$-w$};
\draw[sea,thin] (.44,.445)--(1.25,1.43) node[above right] {$C_x$};
\node[sea] at (1.92,-.84) {$-C_x$};
\end{scope}
\end{tikzpicture}
\caption{The meridian through $h_x$ meets $h(\de_x)$ once. The right panel shows the region $J_x$ in a stereographic view of $E_x=S^2$. A path from $w$ to $-w$ in $J_x$ reverses the equator used in the proof of Theorem~\ref{B}.}\label{fig:equator}
\end{figure}
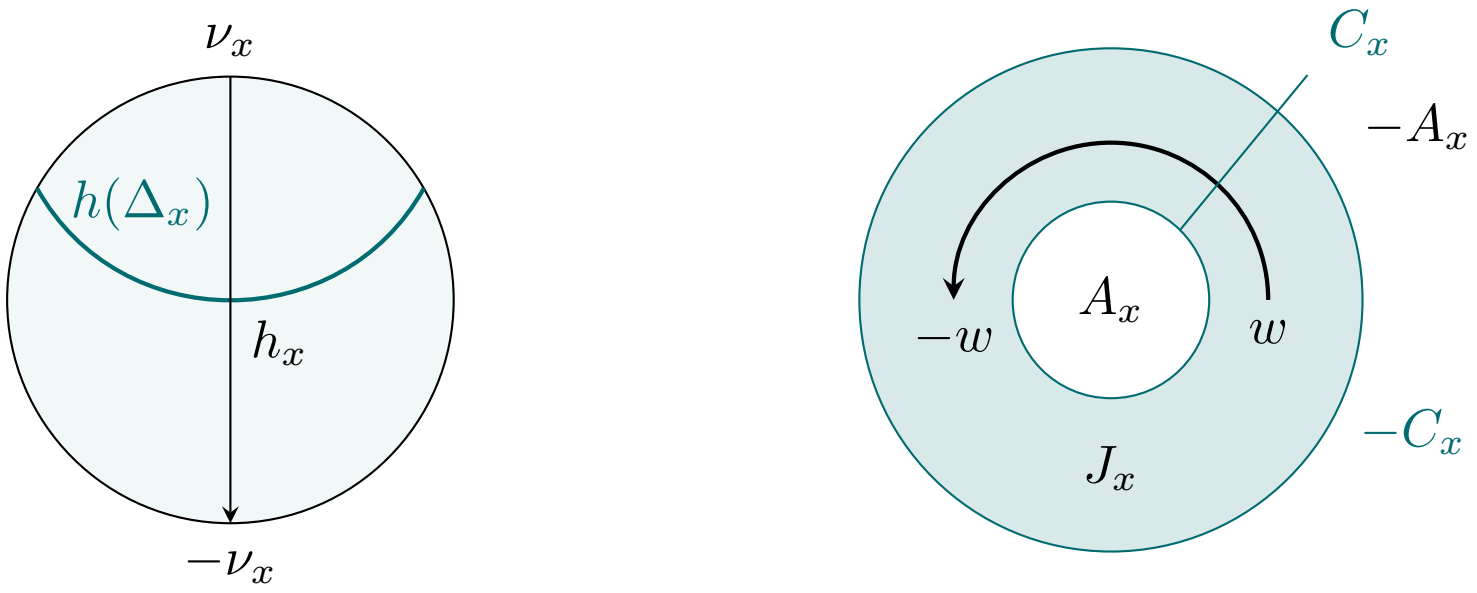

It remains to see that one of the two unit normals at $x$ is distinguished. We consider the meridian
\[
 m(t)=h_x\cos t+\nu_x\sin t,\qquad -\pi/2\le t\le\pi/2.
\]
If $m(t)=h_b$ for $b\in\de_x$, then $h_b\perp dh_x(T_xX)$, so $b=x$ by Lemma~\ref{height}. Thus $m$ meets $h(\de_x)$ only at $h_x$, transversely since $m'(0)=\nu_x$ (Figure~\ref{fig:equator}).

If $\pm\nu_x$ belonged to the same component of $E_x\setminus C_x$, we could close $m$ by a path in that component. The closing path misses the compact disk $h(\de_x)$, so we can push it and the adjacent ends of $m$ slightly into the open hemisphere $\{y\cdot h_x>0\}$ without creating any intersections. In this hemisphere $h(\de_x)\setminus C_x$ is a closed embedded hypersurface. Since the hemisphere is contractible, the loop bounds a disk there. A transverse filling would give a compact one-manifold with just one boundary point as the inverse image of the hypersurface. This is impossible. Thus the endpoints lie in different components, one in $A_x$ and the other in $-A_x$. Since only $\pm\nu_x$ in $E_x$ are perpendicular to $dh_x(T_xX)$, we obtain
\begin{equation}\label{eq:regular}
 d_x(h_x\cdot w)\ne0\qquad(w\in J_x).
\end{equation}
Since the regions move by isotopy and $\pm\nu_x$ never meet $C_x\cup(-C_x)$, the unit normal lying in $A_x$ varies continuously with $x$, and this global unit normal of $h$ in the orientable sphere $S^{n+1}$ orients $X$. This excludes $\RP^2$ in the absence of a critical semicircle.
\end{proof}

\begin{proof}[Completion of Theorem~\ref{A}]
By Proposition~\ref{prop:nonrp2} only $X\cong\RP^2$ remains, with $o=0$, $R=1$ and $\kappa\le\sqrt2$. Without a critical semicircle, Proposition~\ref{orient} contradicts nonorientability. With one, Proposition~\ref{arc} gives a sphere or a finite cover of a torus, neither of which is $\RP^2$. Rescaling proves the assertion.
\end{proof}

To prove Theorem~\ref{B} we will move an equator through a putative double point of $h$. Reversing its normal interchanges the two sides of a disk, whereas the second preimage must stay on the same side throughout the motion.
\begin{proof}[Proof of Theorem~\ref{B}]
Suppose first that a critical semicircle exists. A product of two positive-dimensional spheres has no spherical finite cover: with a circle factor any finite cover has infinite fundamental group, and otherwise the product is simply connected with nonzero intermediate homology. Proposition~\ref{arc} therefore leaves only the sphere $c_0+\rho S(V)$, whose points have norm one because $c_0\perp V$ and $|c_0|=\rho$, so $h=f$ and both are embeddings.

Assume now that no critical semicircle exists. If some $C_x$ contains antipodes, the first case in the proof of Proposition~\ref{orient} gives the embedding of $h$, hence also of $f=rh$. Otherwise the sets $J_x$ in \eqref{eq:band} are defined for all $x$, and we will follow one regular component of a moving level set, even though other components may be singular.

For fixed $w\in S^{n+1}$ put
\[
 Y_w=\{q:h_q\cdot w=0\},\qquad Z_w=\{q:w\in J_q\}\subset Y_w .
\]
Every point of $Z_w$ is regular by \eqref{eq:regular}. We claim that $Z_w$ is a union of components of $Y_w$. The local variation of the regions $J_q$ gives closedness, and also relative openness when $w$ is interior to $J_q$ in $E_q$. At $w=\pm h_a\in\partial J_q$ with $a\in\partial\de_q$, symmetry gives $q\in\partial\de_a$. For every $q'\in\partial\de_a$ we have in turn $a\in\partial\de_{q'}$, hence $\pm h_a\in\pm C_{q'}\subset J_{q'}$, so the whole regular component $\partial\de_a$ lies in $Z_w$. This proves relative openness there too.

We now fix $x$, choose $a\in\partial\de_x$ and let $w_0=h_a$. Since $J_x$ is path connected and contains $\pm C_x$, there is a piecewise smooth path $w:[0,1]\to J_x$ from $w_0$ to $-w_0$. The component $S_t$ of $Y_{w(t)}$ through $x$ lies in $Z_{w(t)}$, so it is compact and regular. We claim that $S_t$ moves by an isotopy. In a closed thin normal collar of $S_{t_0}$ the height has strictly positive normal derivative and strict opposite signs on the two faces of the collar, and these properties persist for $t$ near $t_0$. By the implicit function theorem the height then has a unique zero on each normal fiber, so its zero set in the collar is one connected graph through $x$, isolated by the faces. The graph is open in the level set by the collar description and closed by compactness. Thus $S_t$ varies by isotopy.

Suppose that $b\ne x$ and $h_b=h_x$. Then $b\in Y_{w(t)}$ at every time. Initially $S_0=\partial\de_a$, and $b\notin S_0$ by injectivity of $h$ on $\de_a$, which contains $x$. Membership of $b$ in $S_t$ is locally constant in $t$. At a time of membership the fixed point $b$ remains a zero in the same collar, hence lies on its unique graph. At a time of nonmembership we may choose the collar disjoint from $b$. Consequently $b$ never meets $S_t$.

The two sides of $S_0$ are the interior of $\de_a$ (where $h\cdot w_0>0$) and its exterior. The latter is connected since transverse paths can be rerouted along the connected boundary and pushed slightly outwards. From now on we use only collars disjoint from $b$. In a collar centered at time $t_0$, write the graph as $s=\varphi_t(q)$ with $\varphi_{t_0}=0$, where $s$ is the normal coordinate. For a cutoff $\chi$ supported in the collar and equal to one near zero, the maps
\[
 F_t(q,s)=(q,s+\chi(s)\varphi_t(q))
\]
extend by the identity to diffeomorphisms for $t$ close to $t_0$, since $1+\chi'(s)\varphi_t(q)>0$. They carry $S_{t_0}$ to $S_t$ and positive local sides to positive local sides by continuity of the height gradient. By finite subdivision and composing local transports (from time $t_1$ to $t_2$ we use $F_{t_2}F_{t_1}^{-1}$ in a common chart) we obtain an ambient isotopy fixing $b$. But $S_1=S_0$ and the height has changed sign, so the final diffeomorphism exchanges the interior and the exterior of $\de_a$, which is impossible since it fixes $b$. Thus $h$ and hence $f$ are injective, and compactness gives embeddings. Finally $o\notin f(X)$ since $p>0$.
\end{proof}

\section{Focal radii in the round sphere}\label{sec:focal}
Let $f\colon X^n\to S^{n+1}(1)$ be two-sided and choose a unit normal $\nu$ in the sphere. A parallel displacement of $f$ adds the same angle to every principal angle. This allows us to balance $r_+$ and $r_-$ without changing their sum. We use $D_U\nu=-df(AU)$ and write $\lambda_1\le\dots\le\lambda_n$ for the eigenvalues of $A$, with $\alpha_i=\arctan\lambda_i\in(-\pi/2,\pi/2)$. Reversing $\nu$ exchanges the two focal radii.
\begin{lemma}\label{lem:parallel}
For every $t\in\R$,
\begin{equation}\label{eq:parallel}
 df_t=df\circ(\cos t\,I-\sin t\,A).
\end{equation}
Hence $r_+(x)=\pi/2-\alpha_n(x)$, $r_-(x)=\pi/2+\alpha_1(x)$ and $r_\pm=\min_Xr_\pm(x)$. For $-r_-<t<r_+$ the map $f_t$ is an immersion with unit normal $\nu_t=-\sin t\,f+\cos t\,\nu$, and its principal angles are $\alpha_i+t$.
\end{lemma}
\begin{proof}
Differentiating $\nu$ gives $-df\circ A$ and hence \eqref{eq:parallel}. On the $\lambda_i$-eigenspace the factor $\cos t-\lambda_i\sin t$ equals $\cos(t+\alpha_i)/\cos\alpha_i$, which first vanishes at $t=\pi/2-\alpha_i$ for $t>0$ and at $t=-\pi/2-\alpha_i$ for $t<0$. The first such time over all $i$ gives $r_\pm(x)$, and the minimum over the compact $X$ gives $r_\pm$. For $-r_-<t<r_+$ all factors are positive, so $f_t$ is an immersion. The vector $\nu_t$ is a unit vector orthogonal to $f_t$ and to the image of $df_t$, and $d\nu_t=-df\circ(\sin t\,I+\cos t\,A)=-df_t\circ A_t$ with
\[
 A_t=(\cos t\,I-\sin t\,A)^{-1}(\sin t\,I+\cos t\,A),
\]
whose eigenvalues are $(\sin t+\lambda_i\cos t)/(\cos t-\lambda_i\sin t)=\tan(\alpha_i+t)$.
\end{proof}

\begin{proof}[Proof of Theorem~\ref{C}]
The parallel hypersurface at time
\begin{equation}\label{eq:shift}
 t_0=\frac{r_+-r_-}{2}\in(-r_-,r_+)
\end{equation}
has both focal radii equal to $(r_++r_-)/2$ by Lemma~\ref{lem:parallel}. Suppose $r_++r_-\ge\pi/2$. Then all principal angles of $f_{t_0}$ belong to $[-\pi/4,\pi/4]$, and in particular, for a unit vector $v$ in its induced metric $g_{t_0}$,
\[
 |\II_{f_{t_0}}(v,v)|^2=1+g_{t_0}(A_{t_0}v,v)^2\le2 .
\]
If the sum were greater than $\pi/2$, the last inequality would be strict everywhere. Because $X$ is nonspherical, we deduce from Theorem~\ref{A} that equality holds in the focal bound and that $f_{t_0}$ is a finite covering of an equal-radius Clifford product; in fact Proposition~\ref{prop:nonrp2} suffices, since two-sidedness excludes $\RP^2$.

We put $\rho=1/\sqrt2$ and write $f_{t_0}=(y_1,y_2)$ with $|y_i|=\rho$; by connectedness, after interchanging the factors if necessary, we have $\nu_{t_0}=(y_1,-y_2)$. Since $f=\cos t_0\,f_{t_0}-\sin t_0\,\nu_{t_0}$, the reverse displacement acts by
\[
 (y_1,y_2)\longmapsto\bigl((\cos t_0-\sin t_0)\,y_1,\ (\cos t_0+\sin t_0)\,y_2\bigr)
\]
on the product. We have $|t_0|<\pi/4$ since $r_\pm>0$ and $r_++r_-=\pi/2$. Thus this map is a diffeomorphism onto the Clifford product of radii $a=\cos(\pi/4+t_0)$ and $b=\sin(\pi/4+t_0)$.

Conversely, the vector $\bigl((b/a)y_1,-(a/b)y_2\bigr)$ is a unit normal of $S^j(a)\times S^{n-j}(b)\subset S^{n+1}(1)$ at $(y_1,y_2)$, and differentiating it shows that the principal curvatures are $-b/a$ along the first factor and $a/b$ along the second. Their product is $-1$, so the two principal angles differ by exactly $\pi/2$ at every point, and $r_++r_-=\pi/2$ by Lemma~\ref{lem:parallel}. Finite coverings do not change these local quantities.
\end{proof}

In Z\"uhlke's terms \cite{r14}, the principal radii $\operatorname{arccot}\lambda_i$ of $f$ span the interval $[r_+,\pi-r_-]$, of length $\pi-r_+-r_-$, and \cite[Theorem~(0.4)(a)]{r14} shows that $X$ is diffeomorphic to $S^n$ when this length is less than $\pi/2$. Z\"uhlke's standing assumption that manifolds are oriented holds here, since two-sided hypersurfaces of $S^{n+1}$ are orientable. The same theorem \cite[Theorem~(0.4)(b)]{r14} shows that $f$ itself is an embedding in that case, since the interval does not contain $0$ modulo $\pi$. At equality the situation is different. If $X$ is spherical and $r_++r_-=\pi/2$, the argument above gives $R\kappa\le\sqrt2$ for $f_{t_0}$, so Theorem~\ref{B} shows that $f_{t_0}$ is an embedding. We do not know whether $f$ itself must be embedded at equality, since reversing a parallel shift within the focal radius need not preserve embeddings.

Ge \cite[Theorem~0.7]{r6} bounded the normal injectivity radius of an embedded orientable hypersurface of the unit sphere not homeomorphic to a sphere by $\pi/4$, with equality only for equal-radius Clifford hypersurfaces. Chow and Wan \cite[Theorems~1.1 and~1.2]{r3} obtained a bound of $\pi/4$ on the smaller focal radius for two-sided immersions with $b_p(X;\R)\ne0$, $1\le p\le n/2$, under ambient curvature conditions. Applied to $f_{t_0}$ in the round sphere, their estimate gives the sum bound whenever such a Betti number is nonzero. Theorem~\ref{C} requires no hypothesis on the Betti numbers. For related results using Bochner formulas and width estimates, see \cite{r12,r13}.

The displacement in \eqref{eq:shift} depends on two global extrema. Under the weaker hypothesis of Theorem~\ref{D} there may be no single displacement that works at every point. Instead we use the intrinsic meaning of that hypothesis.
\begin{lemma}\label{lem:pointwise}
At a point $x\in X$, the inequality $r_+(x)+r_-(x)\ge\pi/2$ holds if and only if $1+\lambda_i\lambda_j\ge0$ for all $i\ne j$, that is, if and only if all sectional curvatures of the induced metric at $x$ are nonnegative.
\end{lemma}
\begin{proof}
By Lemma~\ref{lem:parallel}, $r_+(x)+r_-(x)=\pi-(\alpha_n-\alpha_1)$, so the inequality says that $\alpha_i-\alpha_j\le\pi/2$ for all $i,j$. For $\alpha_i>\alpha_j$ this is equivalent to $\cos(\alpha_i-\alpha_j)\ge0$, and after division by $\cos\alpha_i\cos\alpha_j>0$, to $1+\lambda_i\lambda_j\ge0$. By the Gauss equation in $S^{n+1}(1)$, the curvature operator of the induced metric is diagonal in the basis $e_i\wedge e_j$ coming from an orthonormal frame of principal directions, with eigenvalues $1+\lambda_i\lambda_j$, which proves the last assertion.
\end{proof}

\begin{proof}[Proof of Theorem~\ref{D}]
By Lemma~\ref{lem:pointwise} the induced metric has nonnegative sectional curvature, and since $X$ is nonspherical, the classification of Florit and Ziller \cite[Theorems~1 and~2]{r5}, applied to $f$ regarded as an immersion into $\R^{n+2}$, leaves three possibilities.

In their product case, $f=(g_1(x),g_2(y))$ in orthogonal coordinates with the two convex hypersurfaces parametrized independently; since $|g_1(x)|^2+|g_2(y)|^2=1$, each norm is constant and each compact factor fills a round sphere of its own dimension. In dimension three, the lens space case would give a flat point \cite[Theorem~2]{r5} where all three pairwise products of the principal curvatures equal $-1$, yielding $(\lambda_1\lambda_2\lambda_3)^2=-1$, a contradiction.

In the remaining case the universal cover splits isometrically as $S^{n-1}\times\R$ with a product metric. The intrinsic geometry in this case was studied by Cheng \cite[Theorem~2]{cheng}. We show directly that the two extreme principal curvatures are constant.

Let $e_i$ be a unit principal direction. By Lemma~\ref{split} there is a unit $w\perp e_i$ spanning a flat plane with $e_i$. Hence
\[
 0=1+\lambda_i\ip{Aw}w .
\]
It follows that no $\lambda_i$ vanishes and both signs occur; we denote the largest and smallest eigenvalues by $a>0$ and $-b<0$, and nonnegative curvature gives $ab\le1$. For every $\lambda_i>0$, the inequality $-1/\lambda_i=\ip{Aw}w\ge-b$ yields $\lambda_i b\ge1$, whence $\lambda_i=a$ and $ab=1$, and similarly all negative eigenvalues equal $-1/a$.

On the eigenspace of an eigenvalue $\lambda$ of multiplicity $m$ the Ricci tensor is $(m-1)(1+\lambda^2)g$. The line factor has zero Ricci curvature, so one eigenvalue is simple and the other, denoted by $\mu$, has multiplicity $n-1\ge2$. The multiplicities are locally constant since the eigenvalues have opposite signs. After reversing $\nu$ if necessary, $\mu$ is a smooth positive function.

For orthonormal local sections $U,W$ of $E_\mu$, taking the inner product of $(\nabla_UA)W=(\nabla_WA)U$ with $U$ yields $W(\mu)=0$. The simple eigendirection is the kernel of the Ricci tensor and hence the line direction. On its orthogonal complement the Ricci tensor equals $(n-2)(1+\mu^2)g$. This tensor is invariant under translations of the line factor on the universal cover, so $\mu$ is constant along that direction as well. The two principal angles are now constant and differ by $\pi/2$. Thus $r_++r_-=\pi/2$, and Theorem~\ref{C} gives the desired covering.
\end{proof}

Since Clifford products have $r_+(x)+r_-(x)=\pi/2$ everywhere, Theorem~\ref{D} also shows that the strict pointwise inequality implies that $X$ is spherical. For $n=2$ this follows from Gauss--Bonnet. The equality statement, however, fails for surfaces. For a nonspherical surface, Lemma~\ref{lem:pointwise} and Gauss--Bonnet show that the pointwise condition means that $X$ is a flat torus with $\det A=-1$, and such tori need not be Clifford tori. We use the Hopf fibration $\pi\colon S^3\to S^2(1/2)$, whose fibers are the orbits of $z\mapsto e^{i\theta}z$ on $S^3\subset\mathbb C^2$; with the base of radius $1/2$ it is a Riemannian submersion. For a closed curve $\gamma$ in the base, Pinkall \cite[\S2]{pinkall} calls $\pi^{-1}(\gamma)$ the Hopf torus of $\gamma$ and shows that it is flat.
\begin{prop}\label{prop:hopf}
Let $\gamma$ be a smooth simple closed curve in $S^2(1/2)$ whose geodesic curvature is not constant. Then $\pi^{-1}(\gamma)$ is an embedded flat torus in $S^3$ with $r_+(x)+r_-(x)=\pi/2$ at every point, whose principal curvatures are not constant. In particular it is not a finite covering of a Clifford torus, and $r_++r_-<\pi/2$.
\end{prop}
\begin{proof}
Since $\gamma$ is embedded and $\pi$ is a submersion, $\pi^{-1}(\gamma)$ is an embedded closed surface, a principal circle bundle over a circle and hence a torus. We take a horizontal lift $\tilde\gamma$ of $\gamma$ parametrized by arclength $s$, so that $|\tilde\gamma'|=1$ and $\ip{\tilde\gamma'}{i\tilde\gamma}=0$, and we parametrize the torus locally by $f(s,\theta)=e^{i\theta}\tilde\gamma(s)$. The vectors $f_s=e^{i\theta}\tilde\gamma'$ and $f_\theta=ie^{i\theta}\tilde\gamma$ are orthonormal, so the induced metric is $ds^2+d\theta^2$ and the torus is flat. The vector $\nu=if_s$ is a unit normal in $S^3$, being orthogonal to $f$, $f_s$ and $f_\theta$. Since $f_{\theta\theta}=-f$, $f_{s\theta}=if_s=\nu$ and $\ip{f_{ss}}\nu=\ip{\tilde\gamma''}{i\tilde\gamma'}$, the shape operator in the frame $f_s,f_\theta$ is
\[
 \begin{pmatrix}k(s)&1\\1&0\end{pmatrix},\qquad k(s)=\ip{\tilde\gamma''(s)}{i\tilde\gamma'(s)}.
\]
Here $k$ is, up to sign, the geodesic curvature of $\gamma$. Indeed, $i\tilde\gamma'$ is the horizontal unit vector orthogonal to $\tilde\gamma'$, and since $\pi$ is a Riemannian submersion, the covariant acceleration of a horizontal lift is the horizontal lift of the acceleration of the base curve. The determinant is $-1$, so $1+\lambda_1\lambda_2=0$ and $r_+(x)+r_-(x)=\pi/2$ at every point by Lemmas~\ref{lem:parallel} and~\ref{lem:pointwise}. The larger principal curvature $(k+\sqrt{k^2+4})/2$ is a strictly increasing function of $k$, and $k$ is not constant, so the principal curvatures are not constant, whereas those of a finite covering of a Clifford torus are. Finally, the larger principal angle $\alpha_2$ is not constant and $\alpha_1=\alpha_2-\pi/2$, so $\max\alpha_2-\min\alpha_1>\pi/2$, and $r_++r_-<\pi/2$ by Lemma~\ref{lem:parallel}.
\end{proof}

The use of the round sphere enters when we regard $f_{t_0}$ as a Euclidean immersion. The shift itself works in any complete ambient manifold. Indeed, by Gauss's lemma the unit velocities of the normal geodesics remain normal to each regular parallel immersion. Starting these geodesics at time $t_0$ changes the two first focal times to $r_+-t_0$ and $r_-+t_0$. Thus in sectional curvature at least one the estimate of Chow and Wan \cite[Corollary~1.3]{r3} applied after this shift gives $r_++r_-\le\pi/2$ when $b_1(X;\R)\ne0$. The question of ambient rigidity in Gromov's conjecture \cite[\S10.D]{r8} lies beyond the argument here.

\section{The role of the ambient dimension}\label{sec:gap}

One extra normal direction changes both conclusions of Theorems~\ref{A} and~\ref{B}. We first consider the Veronese immersion of $\RP^2$ and its lift to $S^2$. The lift takes values in the unit sphere of the five-dimensional space of traceless symmetric $3\times3$ matrices with the Frobenius norm,
\[
 f(x)=\sqrt{3/2}\,(xx^T-I/3),\qquad x\in S^2.
\]
The map identifies antipodal points and induces $3g_{\rm round}$. Along a round unit speed geodesic with tangent $v$, differentiation twice in induced arclength gives $2\sqrt{3/2}(vv^T-xx^T)/3$, of norm $\sqrt{4/3}$. Thus the projective plane lies below the bound in Theorem~\ref{A}, and its spherical double cover fails to be embedded even below that bound.

The next example concerns equality. In codimension three the normal spaces at the endpoints of a critical semicircle can differ. For $n=2$ the map below is, up to scaling and a permutation of coordinates, Armstrong's embedding of the Klein bottle \cite[Chapter~4, \S4.2, Exercise~11]{armstrong}. We compute its normal curvature and give the construction in every dimension. As before, $\rho=1/\sqrt2$.
\begin{prop}\label{twist}
For each $n\ge2$ a closed connected nonorientable $n$-manifold embeds in $S^{n+2}(1)\subset\R^{n+3}$ with maximum Euclidean normal curvature $\sqrt2$, a critical semicircle through every point and full affine span.
\end{prop}
\begin{proof}
For $n\ge2$ write $x=(q,v)\in S^{n-1}\subset\R\oplus\R^{n-1}$. Let $u(t)=(\cos t,\sin t)$ and $y(t)=(\cos 2t,\sin 2t)$, with $t$ taken modulo $2\pi$, and define
\[
 F(x,t)=\rho\big(q u(t),v,y(t)\big)\in S^{n+2}\subset\R^{n+3}.
\]
The free involution $(q,v,t)\mapsto(-q,v,t+\pi)$ preserves $F$. Conversely, equality of images first gives equality of the last coordinates, hence the parameters $t$ agree modulo $\pi$, and the remaining coordinates then give precisely the identity or this involution. The metric is
\[
 g=\rho^2(g_{S^{n-1}}+(4+q^2)dt^2).
\]
By compactness the quotient embeds; it is the mapping torus of a reflection of $S^{n-1}$, hence nonorientable (the Klein bottle when $n=2$). The full image has affine span $\R^{n+3}$, since differences at two values of $t$ (such as $0$ and $\pi/2$) span the first $n+1$ coordinates and fiber averages run over a circle in the last two coordinates. In particular it is not congruent to a Clifford product even after inclusion in a larger space.

We compute the second fundamental form before passing to the quotient. For a round unit tangent $U=(a,b)$ to $S^{n-1}$, let $Z=(qu,v,0)$ and $Y=(0,0,y)$, which are orthogonal unit normal vectors. Differentiating in a round geodesic and projecting to the normal space gives
\[
 \rho^{-1}\II(U,U)=-Z,\qquad
 \rho^{-1}\II(\partial_t,\partial_t)=-q^2 Z-4Y.
\]
For the second identity we project $(-qu,0,-4y)$ off the fiber tangents. The mixed term $B=\rho^{-1}\II(U,\partial_t)$ is $(au',0,0)$ projected off $(qu',0,y')$, so $B\perp Z,Y$ and $|B|^2=4a^2/(4+q^2)\le1$. For $D=\lambda U+\mu\partial_t$ this yields
\[
 \rho^{-2}|\II(D,D)|^2=(\lambda^2+q^2\mu^2)^2+16\mu^4+4\lambda^2\mu^2|B|^2
 \le(\lambda^2+(4+q^2)\mu^2)^2 .
\]
The right-hand side is $\rho^{-4}|D|_g^4$, so $\kappa\le1/\rho$. Since the ambient acceleration $-\rho Z$ of each fiber round geodesic is already normal, the fibers are totally geodesic in the source, so every fiber great semicircle is critical and $\kappa=1/\rho$.
\end{proof}
For opposite fiber points with $q\ne0$, the base tangent lines are spanned by $(qu',0,y')$ and $(-qu',0,y')$. These lines are distinct and perpendicular to the common fiber tangent space, so the normal spaces differ and the two decompositions used in \eqref{eq:test} need no longer agree up to the sign of $B$. For a nonnegatively curved codimension-two immersion of the same quotient manifold, see Florit and Ziller \cite[Example~1]{r5}.

We now return to codimension two, writing $C_N(X)$ for the infimum of $R\kappa$ over immersions of $X$ in $\R^N$, or equivalently of $\kappa$ over immersions in the closed unit ball. Theorem~\ref{A} excludes equality for $S^2\times\T^2$ in $\R^6$, but that alone gives no gap for the infimum. We will obtain one by replacing sectional curvature with bi-Ricci curvature.
\begin{theorem}\label{biric}
There are constants $\epsilon>0$ and $0<\beta<2$ such that every smooth immersion of a closed four-manifold in the closed unit ball of $\R^6$ with $\kappa\le\sqrt{12/5}+\epsilon$ has $g_\beta=r^{-2\beta}g$ of positive bi-Ricci curvature. In particular $C_6(S^2\times\T^2)>\sqrt{12/5}$.
\end{theorem}
The metrics $g_\beta=r^{-2\beta}g$ interpolate between $g$ and the inverted metric $g_F=r^{-4}g$. For an orthonormal four-frame,
\[
 \mathrm{BiRic}_{12}=\mathrm{Ric}_{11}+\mathrm{Ric}_{22}-K_{12}
 =\sum_{j=3,4}\bigl(\tfrac12K_{12}+K_{1j}+K_{2j}\bigr).
\]
It therefore suffices to make the sum in parentheses positive for every orthonormal triple.

We fix $\kappa\le k<2$ and a $g$-orthonormal triple $e_1,e_2,e_3$, and on its span we put
\[
 U=(r^2/p)\ip{\II_f}{\xi},\qquad V=(r^2/p)\ip{\II_f}{\nu}.
\]
By \eqref{eq:radial} we have $r^2\le p$, so $(U,V)$ satisfies the \emph{disk bound}
\begin{equation}\label{eq:disk}
 |(U(v,v),V(v,v))|\le k \qquad(|v|=1).
\end{equation}
We write $K_{ij}(D,V)$ for the sum of the principal $ij$-minors of order two of $D$ and $V$. With $a_i=f\cdot df(e_i)$, the sectional curvature of the same plane in $g_\beta$ satisfies
\begin{equation}\label{eq:conformal}
 \frac{r^{4-2\beta}}{p^2}K_{\beta,ij}
 =K_{ij}(\beta I+U,V)+\beta(2-\beta)\frac{r^2-a_i^2-a_j^2}{p^2}.
\end{equation}
To derive it, we insert $\psi=-\beta\log r$, $\psi_i=-\beta a_i/r^2$ and
$\psi_{ii}=-\beta(1+p\ip{\II_f(e_i,e_i)}{\xi})/r^2+2\beta a_i^2/r^4$ into the conformal change formula \cite[(7)]{r2} and use the Gauss equation. The fraction is at least one since $a_i^2+a_j^2\le r^2-p^2$. For $0\le\beta\le2$ the weighted sum, scaled as in \eqref{eq:conformal}, is therefore bounded below by
\[
 P_\beta=\tfrac12K_{12}+K_{13}+K_{23}+\tfrac52\beta(2-\beta),
 \qquad K_{ij}=K_{ij}(\beta I+U,V).
\]
The quadratic terms cancel, so $P_\beta$ is affine in $\beta$. We state the algebraic estimate that permits a single choice of $\beta$ for all triples and first deduce the theorem from it.

\begin{lemma}\label{lem:P2}
For all pairs of symmetric forms on $\R^3$ satisfying the disk bound \eqref{eq:disk} with $k_0=\sqrt{12/5}$, $P_2\ge0$. At every zero, $\partial_\beta P_\beta|_{\beta=2}=-1$.
\end{lemma}

\begin{proof}[Proof of Theorem~\ref{biric}]
The pairs satisfying the disk bound \eqref{eq:disk} with $k_0$ form a compact set by polarization. By Lemma~\ref{lem:P2} the slope is negative on an open neighborhood of the zero set of $P_2$, and on the compact complement $P_2$ has a positive minimum while the slope is bounded. Since $P_\beta$ is affine in $\beta$, a single $\beta<2$ close enough to two therefore gives strict positivity throughout. Rescaling the pair and using uniform continuity extends positivity to the bound $k_0+\epsilon<2$ for some $\epsilon>0$. Applying \eqref{eq:conformal} to the two triples of a four-frame gives positive bi-Ricci curvature. Brendle--Hirsch--Johne \cite[Definition 1.1 and Corollary 1.6]{r1} exclude such a metric on $S^2\times\T^2$, so its infimum is at least $k_0+\epsilon$.
\end{proof}

To prove Lemma~\ref{lem:P2}, we reduce $P_2$ to a linear function of three weights in $[1/2,1]$, check the vertices of this cube, and compute the slope at the resulting zeros.

\begin{proof}[Proof of Lemma~\ref{lem:P2}]
We write $k=k_0$ and $D=2I+U$, which is positive definite since $k<2$, and choose a $D$-orthonormal basis $u_i$ diagonalizing $V$, with diagonal entries $\lambda_i$. This change of basis is a congruence, so we must retain the Euclidean Gram matrix and put
\[
 G=(\ip{u_i}{u_j}),\quad h_i=G_{ii},\quad e=(1,0),\quad
 z_i=(1,\lambda_i)/h_i=2e+w_i,\quad |w_i|\le k.
\]
Here $z_i$ is the value of the pair $(D,V)$ on the Euclidean unit vector $u_i/|u_i|$, so that $w_i$ is the value of $(U,V)$ there and the disk bound \eqref{eq:disk} gives $|w_i|\le k$. The curvature form of $(D,V)$ on $\Lambda^2\R^3$, whose diagonal entries give $K_{ij}(D,V)$ in \eqref{eq:conformal}, is diagonal on $u_i\wedge u_j$ with entries $1+\lambda_i\lambda_j=h_ih_j z_i\cdot z_j$. Hence
\begin{equation}\label{eq:weights}
 P_2=\frac{h_1h_2h_3}{\det G}\sum_{i<j}\alpha_\ell z_i\cdot z_j,\qquad
 \alpha_\ell=1-\frac{\ip{u_\ell}{e_3}^2}{2h_\ell},\quad \{i,j,\ell\}=\{1,2,3\}.
\end{equation}
To see this, we expand $e_a\wedge e_b$ in the basis $u_i\wedge u_j$ and wedge with $u_\ell$. Only the $ij$ term survives, and since $e_a\wedge e_b\wedge u_\ell=\pm\ip{u_\ell}{e_c}e_1\wedge e_2\wedge e_3$ for the complementary index $c$, while $u_1\wedge u_2\wedge u_3=\pm(\det G)^{1/2}e_1\wedge e_2\wedge e_3$, its coefficient squared is $\ip{u_\ell}{e_c}^2/\det G$. Summing over $ab$ with half weight on $12$, and using $\sum_c\ip{u_\ell}{e_c}^2=h_\ell$, gives \eqref{eq:weights}.

The weights lie in $[1/2,1]$, since $\ip{u_\ell}{e_3}^2\le h_\ell$. For fixed $z_i$ the sum is linear in the weights, so it suffices to check the vertices of the cube $[1/2,1]^3$. Completing squares gives
\begin{align*}
 S:=\sum_{i<j}z_i\cdot z_j
 &=4-\tfrac12\sum_i|w_i|^2+\tfrac12|4e+\textstyle\sum_i w_i|^2\ge2/5,\\
 z_i\cdot z_j&=2-\tfrac12(|w_i|^2+|w_j|^2)+\tfrac12|2e+w_i+w_j|^2\ge-2/5 .
\end{align*}
At the two equal-weight vertices the sum is a positive multiple of $S$, hence positive. If only $\alpha_\ell$ equals one, then $(S+z_i\cdot z_j)/2>0$, since equality in both bounds would give $2e+w_i+w_j=0$ and $4e+\sum_mw_m=0$, whence $w_\ell=-2e$, contrary to $|w_\ell|\le k<2$.

For two weights equal to one we relabel so that the half weight falls on $z_1\cdot z_2$, put $v=z_1+z_2$, and use $|z_i|^2\le4e\cdot z_i+k^2-4$ with $|v|^2\le2(|z_1|^2+|z_2|^2)$ to get $e\cdot v\ge |v|^2/8+2-k^2/2$. Writing $\tfrac12z_1\cdot z_2=\tfrac14(|v|^2-|z_1|^2-|z_2|^2)$ and using $z_3\cdot v\ge2e\cdot v-k|v|$, we obtain
\begin{align*}
 \tfrac12z_1\cdot z_2+z_3\cdot v
 &\ge\tfrac14|v|^2+e\cdot v+2-k^2/2-k|v|\\
 &\ge\tfrac38(|v|-4k/3)^2+4-5k^2/3= \tfrac38(|v|-4k/3)^2 .
\end{align*}
This proves $P_2\ge0$. Equality in the last estimate requires $z_1=z_2=z$ by equality in $|v|^2\le2(|z_1|^2+|z_2|^2)$, together with $|z|=2k/3$, $e\cdot z=2/3$, $|z-2e|=k$ and $z_3=2e-\tfrac32z$. Thus $e\cdot z_3=1$ and $z\cdot z_3=-4/15$, while $z_1\cdot z_2=|z|^2=16/15$. Now suppose that $P_2=0$; then by the vertex computations the minimum of the linear function of the weights is zero only at a vertex of the last type in this configuration. Since all coefficients $16/15$, $-4/15$, $-4/15$ are nonzero, this vertex is the unique minimizer on the cube up to relabeling. Hence $\alpha_3=1/2$ and $\alpha_1=\alpha_2=1$, meaning $u_3\parallel e_3$ and $u_1,u_2\perp e_3$.

To see $u_1\perp u_2$, we evaluate $(D,V)$ on the Euclidean normalization of $u_1+su_2$. The derivative at $s=0$ is $-2G_{12}z/h_1$ by diagonalization. This curve lies in the disk about $2e$ of radius $k$ and starts on its boundary, so its derivative is perpendicular to $z-2e$. Since $z\cdot(z-2e)=-4/15$, we obtain $G_{12}=0$. On the plane orthogonal to $e_3$, the form $D$ therefore takes the value $e\cdot z=2/3$ on the orthonormal pair $u_1/|u_1|$, $u_2/|u_2|$ and vanishes on its mixed term; with $D(e_3,e_3)=e\cdot z_3=1$, this gives $D=\operatorname{diag}(2/3,2/3,1)$ in the original frame, and differentiating yields
\[
 \partial_\beta P_\beta|_{\beta=2}=\tfrac32(D_{11}+D_{22})+2D_{33}-5=-1.\qedhere
\]
\end{proof}

The dependence on ambient dimension is already visible in two examples. By Theorem~\ref{A}, Theorem~\ref{biric} and the high-codimension constructions of Chodosh and Li (\cite[Proposition~8]{r2} for $S^2\times S^2$ and \cite[Proposition~10]{r2} for $S^2\times\T^2$),
\begin{align*}
 C_6(S^2\times S^2)&=\sqrt2, &
 C_N(S^2\times S^2)&\le\sqrt{5/3} &&(N\ge14),\\*
 C_6(S^2\times\T^2)&>\sqrt{12/5}, &
 C_N(S^2\times\T^2)&\le\sqrt{9/5} &&(N\ge24).
\end{align*}
Both the exact value of $C_6(S^2\times\T^2)$ and the first dimension $N$ for which $C_N(S^2\times S^2)<\sqrt2$ remain to be determined.

\par\medskip
\begingroup
\interlinepenalty=10000
\noindent\textit{Acknowledgments.} We thank Professor Jian Ge for helpful discussions and valuable suggestions.

\smallskip
\noindent\textit{Declaration of AI use.} We used ChatGPT to explore proof strategies, draft proofs and examples, check calculations, search the literature, and prepare the text and figures. We rewrote the proof of Lemma~\ref{radial} using gradient flow and the equality argument in Proposition~\ref{prop:nonrp2} using the constant rank theorem. We take joint responsibility for the mathematical arguments and their presentation.

\par\endgroup

\end{document}